\documentclass[11pt,reqno]{amsart}

\usepackage{geometry}
\usepackage{graphicx,float}
\usepackage[hidelinks]{hyperref}
\usepackage{booktabs} 

\RequirePackage{amsthm,amsmath,amsfonts,amssymb,dsfont,xcolor,tikz}

\newif\ifshowchanges
\showchangestrue

\theoremstyle{plain}
\newtheorem{theorem}{Theorem}[section]
\newtheorem{proposition}{Proposition}[section]
\newtheorem{lemma}{Lemma}[section]
\newtheorem{corollary}{Corollary}[section]

\theoremstyle{definition}

\newtheorem{assumption}{Assumption}[section]
\newtheorem{remark}{Remark}[section]

\newcommand{\mathbbm}[1]{\mathds{#1}}
\newcommand{\R}{\mathbb{R}}

\newcommand{\E}{\mathbb{E}}
\newcommand{\Prob}{\mathbb{P}}

\newcommand{\calF}{\mathcal{F}}

\newcommand{\calX}{\mathcal{X}}
\newcommand{\calY}{\mathcal{Y}}

\newcommand{\sfW}{\mathsf{W}}
\newcommand{\sfKL}{\mathsf{KL}}
\newcommand{\sfH}{\mathsf{H}}

\newcommand{\ind}{\mathbbm{1}}

\renewcommand{\div}{\mathrm{div}}

\newcommand{\TV}{\mathsf{d}_{\mathrm{TV}}}

\DeclareMathOperator{\dist}{dist}
\DeclareMathOperator{\op}{op}

\DeclareMathOperator{\Cov}{Cov}

\DeclareMathOperator{\spt}{spt}
\DeclareMathOperator{\inte}{int}

\DeclareMathOperator{\Lip}{Lip}

\DeclareMathOperator{\diam}{diam}
\DeclareMathOperator*{\argmin}{argmin}

\begin{document}
\title[Stability of entropic maps]{Stability of entropic maps with statistical applications}
\thanks{K. Kato is partially supported by NSF grant DMS-2413405.}
\date{First version: December 13, 2026. This version: \today.}

\author[K. Kato]{Kengo Kato}
\address[K. Kato]{
Department of Statistics and Data Science, Cornell University.
}
\email{kk976@cornell.edu}

\author[B. Wang]{Boyu Wang}
\address[B. Wang]{
Department of Statistics and Data Science, Cornell University.
}
\email{bw563@cornell.edu}

\begin{abstract}
Entropic regularization provides a computationally efficient approximation to classic optimal transport problems. For the quadratic ground cost and marginals on $\mathbb{R}^d$, an entropic variant of the Brenier map is obtained by taking the barycentric projection of the entropic optimal coupling, which we call the entropic map. In this work, we study stability of entropic maps when both marginals vary, where the target is the (unregularized) Brenier map. Under a strongly convex Brenier potential with Lipschitz gradient,  we establish a novel stability bound for entropic maps, which enables decoupling the regularization parameter and sampling errors when applied to empirical estimation. When independent samples of size $n$ from both marginals are available, our stability bound yields $O(n^{-2/d})$ rates in $d > 4$, under the squared $L^2$-norm with respect to the population input marginal, for the plug-in empirical entropic map with a suitably vanishing regularization parameter. We also establish error bounds that take into account early stopping of the Sinkhorn algorithm.

\end{abstract}

\maketitle

\section{Introduction}
\subsection{Overview}

Stability of Brenier (or optimal transport) maps has seen extensive research activity in recent years. For two marginal distributions $\mu,\nu$ on $\R^d$ with finite second moments, where $\mu$ is absolutely continuous, the \textit{Brenier map} \cite{brenier1991polar}, $T^{\mu,\nu}$, transporting $\mu$ onto $\nu$, induces the optimal coupling for the optimal transport problem with quadratic ground cost,
\begin{equation}
\inf_{\pi \in \Pi(\mu,\nu)} \int \frac{1}{2}\|x-y\|^2 \, d\pi(x,y),
\label{eq: W2}
\end{equation}
where $\Pi(\mu,\nu)$ denotes the collection of couplings for $(\mu,\nu)$. Any coupling is a joint distribution with marginals $\mu,\nu$. See \cite{villani2009optimal,santambrogio2015optimal} for background on optimal transport.  The Brenier map can be
characterized as a $\mu$-a.e. unique transport map given by the gradient of a convex function.
Let $\hat{\nu}$ be another (output) marginal with a finite second moment. Various works have established stability results for $T^{\mu,\nu}$ with varying output marginals of the form,
\begin{equation}
\| T^{\mu,\hat{\nu}} - T^{\mu,\nu}\|_{L^2(\mu)} \lesssim  \sfW_2^q(\hat{\nu},\nu)
\label{eq: stability one-marginal}
\end{equation}
for some $q > 0$, where $\sfW_2$ denotes the $2$-Wasserstein distance and $\lesssim$ denotes an inequality up to a constant; see the literature review below. Motivated by statistical applications, the recent work by \cite{balakrishnan2026stability} considered varying both marginals, from $(\mu,\nu)$ to $(\hat{\mu},\hat{\nu})$, and established that, when the Brenier potential $\varphi$ for $(\mu,\nu)$ (i.e., a convex function such that $T^{\mu,\nu} = \nabla \varphi$) is $\alpha$-strongly convex and $\beta$-smooth\footnote{We say that a differentiable function $\varphi: \calX \to \R$, defined on a convex set $\calX$ with nonempty interior, is \textit{$\alpha$-strongly convex} if $\varphi(y) - \varphi(x) - \langle \nabla \varphi(x),y-x \rangle \ge (\alpha/2)\|y-x\|^2$ for $x,y \in \calX$, and \textit{$\beta$-smooth} if $\nabla \varphi$ is $\beta$-Lipschitz.} for some $\alpha,\beta > 0$, 
\begin{equation}
\E_{(X,Y) \sim \hat{\pi}} \big[\|Y-T^{\mu,\nu}(X)\|^2 \big] \lesssim \sfW_2^2(\hat{\mu},\mu) + \sfW_2^2(\hat{\nu},\nu),
\label{eq: stability two-marginal}
\end{equation}
where $\hat{\pi}$ is any optimal coupling for $\sfW_2(\hat{\mu},\hat{\nu})$ and the hidden constant depends only on $(\alpha,\beta)$. Here both $\hat{\mu},\hat{\nu}$ may be discrete. When two independent samples of size $n$ from $\mu,\nu$ are available, in $d > 4$, the stability bound in (\ref{eq: stability two-marginal}) enables establishing $O(n^{-2/d}\log n)$ rates under $\| \cdot \|_{L^2(\mu)}^2$ for the one-nearest neighbor (NN) estimator for $T^{\mu,\nu}$ from \cite{manole2024plugin}, which agree with the minimax lower bound, up to a logarithmic factor, from \cite{hutter2021minimax} under the said assumption; see Corollary~5 in \cite{balakrishnan2026stability}.

Another natural estimator for the Brenier map is the empirical \textit{entropic map} with a vanishing regularization parameter \cite{pooladian2021entropic}. For a given regularization parameter $\varepsilon > 0$, consider the entropically regularized optimal transport problem with quadratic ground cost,
\begin{equation}
\inf_{\pi \in \Pi(\mu,\nu)} \int \frac{1}{2}\|x-y\|^2 \, d\pi(x,y) + \varepsilon \sfKL (\pi \| \mu \otimes \nu),
\label{eq: EOT}
\end{equation}
where $\sfKL$ denotes the Kullback--Leibler divergence (relative entropy) defined by
\[
\sfKL (P \| Q) = 
\begin{cases}
\int \log \frac{dP}{dQ} \, dP & \text{if $P \ll Q$}, \\
\infty & \text{otherwise}.
\end{cases}
\]
The entropic map, denoted by $T_{\varepsilon}^{\mu,\nu}$, is defined by $T_{\varepsilon}^{\mu,\nu} = \E_{(X,Y) \sim \pi_\varepsilon}[Y \mid X=\cdot]$, where $\pi_\varepsilon$ is the optimal solution to the regularized optimal transport problem (\ref{eq: EOT}).  The entropic map is uniquely defined even when $\mu,\nu$ are both discrete, and when $\mu,\nu$ are compactly supported, it admits a canonical extension to a smooth map on $\R^d$. 
A few notable properties of the entropic map include:
\begin{itemize}
\item The entropic map is amenable to efficient computation via the \textit{Sinkhorn algorithm} \cite{cuturi2013sinkhorn,peyre2019computational}, when both marginals are discrete.
\item Even for discrete marginals, the entropic map admits a smooth extension that agrees with the gradient of a convex function \cite{chewi2023an}. As such, while $T_\varepsilon^{\mu,\nu} \ne T^{\mu,\nu}$ in general, the entropic map agrees with the Brenier map transporting $\mu$ onto a biased output distribution, $(T_\varepsilon^{\mu,\nu})_{\#}\mu$.
\end{itemize}
 The latter aspect is not shared by the one-NN estimator, which is piecewise constant (cf.  Figure \ref{fig: entropic-vs-1nn} below). 
Despite such desirable properties, the literature still lacks a stability bound for the entropic map, comparable to (\ref{eq: stability two-marginal}), which leads to $O(n^{-2/d})$ rates for the empirical entropic map with $\varepsilon = \varepsilon_n \downarrow 0$, under conditions on $(\mu,\nu)$ where the minimax rate stays with $n^{-2/d}$; see the literature review below. Here the target is the (population) Brenier map, and the empirical entropic map is defined by plugging the empirical distributions into the entropic map.  

The goal of this work is to fill this gap. We focus on compactly supported marginals. Under the assumptions that the Brenier potential for $(\mu,\nu)$ is $\alpha$-strongly convex and $\beta$-smooth for some $\alpha,\beta>0$, and that $\mu$ satisfies a doubling condition, we establish in Theorem \ref{thm: stability} below that, for any pair of marginals $(\hat{\mu},\hat{\nu})$ whose supports are contained in the supports of $(\mu,\nu)$, and for any $\varepsilon > 0$,
\[
\|T^{\hat{\mu},\hat{\nu}}_\varepsilon - T^{\mu,\nu}\|_{L^2(\mu)}^2 \lesssim \sfW_2^2(\hat{\mu},\mu) + \sfW_2^2(\hat{\nu},\nu) + \varepsilon,
\]
where the hidden constant depends only on $d, \alpha, \beta$, and the constant appearing in the doubling condition. In particular, when $(\hat{\mu},\hat{\nu})$ are the empirical distributions, Theorem~1 in \cite{fournier2015on} and the preceding stability bound yield $O(n^{-2/d})$ rates for the empirical entropic map in $d > 4$, provided that $\varepsilon =  O(n^{-2/d})$, improving the result of \cite{pooladian2021entropic}. Further, we establish error bounds for the empirical entropic map that account for early stopping of the Sinkhorn algorithm. In particular, we establish that the empirical entropic map, computed using the Sinkhorn algorithm with an appropriate stopping rule, achieves $O(n^{-2/d})$ rates with $O(n^{2+4/d})$ computational complexity. 

The proof of our stability bound in Theorem~\ref{thm: stability} involves several novel ideas we wish to highlight here. Our approach directly compares the perturbed entropic map with the Brenier map, which avoids decomposing the error into $\|T_\varepsilon^{\hat{\mu},\hat{\nu}} - T_\varepsilon^{\mu,\nu}\|_{L^2(\mu)}^2$ (common-$\varepsilon$ error) and $\|T_\varepsilon^{\mu,\nu} - T^{\mu,\nu}\|_{L^2(\mu)}^2$ (entropic bias). Denote by $\hat{\pi}_\varepsilon$ the optimal solution to (\ref{eq: EOT}) with $(\mu,\nu) = (\hat{\mu},\hat{\nu})$. 
Our proof first finds a bound on
\begin{equation}
\E_{(X,Y) \sim \hat{\pi}_\varepsilon} \big[\|Y-T^{\mu,\nu}(X)\|^2\big].
\label{eq: intermediate}
\end{equation}
Similar to one-marginal stability bounds from \cite{manole2024plugin,balakrishnan2026stability},  we exploit $\alpha$-strong convexity and $\beta$-smoothness of the Brenier potential to reduce the problem to finding a coupling $\pi$ for $(\hat{\mu},\hat{\nu})$ for which one can find, simultaneously, suitable bounds on $\E_{(X,Y) \sim \pi}[\|Y-T^{\mu,\nu}(X)\|^2]$ and $\sfKL (\pi \| \hat{\mu} \otimes \hat{\nu})$. The difficulty lies in bounding $\sfKL (\pi \| \hat{\mu} \otimes \hat{\nu})$, and we adapt a block approximation scheme from \cite{carlier2017convergence,carlier2023convergence} and use a recursive argument to find an upper bound $\lesssim$ $\sfW_2^2(\hat{\mu},\mu) +\sfW_2^2(\hat{\nu},\nu) + \varepsilon$ for (\ref{eq: intermediate}); see the proof of Proposition~\ref{prop: one-sample stability} and Remarks \ref{rem: entropic bias} and \ref{rem: gap function} below. 
The quantity (\ref{eq: intermediate}) provides an upper bound on $\| T_\varepsilon^{\hat{\mu},\hat{\nu}} - T^{\mu,\nu}\|_{L^2(\hat{\mu})}^2$, where the $L^2$-norm is evaluated with respect to $\hat{\mu}$. Another step is to replace $L^2(\hat{\mu})$ with $L^2(\mu)$, for which the doubling condition on $\mu$ plays a key role; see the proof of Proposition~\ref{prop: two-sample stability} below. Indeed, for $\hat{\kappa}_x^\varepsilon$ denoting the conditional distribution of $Y$ given $X$ under $\hat{\pi}_\varepsilon$, which admits a canonical extension to $x \in \R^d$ (see Section \ref{sec: preliminaries}),  Proposition~\ref{prop: two-sample stability} finds a bound on  
\[
\iint \|y-T^{\mu,\nu}(x)\|^2 \, d\hat{\kappa}_x^\varepsilon (y) d\mu(x),
\]
that involves $\E_{(X,Y) \sim \hat{\pi}_\varepsilon} [\|Y-T^{\mu,\nu}(X)\|^2] = \iint \|y-T^{\mu,\nu}(x)\|^2 \, d\hat{\kappa}_x^\varepsilon (y) d\hat{\mu}(x)$. To this end, we use a geometric argument to compare tail probabilities of $\|y-T^{\mu,\nu}(x)\|$ under $\hat{\kappa}_x^\varepsilon$ and $\hat{\kappa}_z^\varepsilon$ for $x \ne z$, which gives a desired estimate. 

We stress that the stability bound in Theorem~\ref{thm: stability} is a deterministic result that does not rely on data-generating mechanisms. While we specialize to empirical distributions from independent samples, our stability bound can be applied to dependent data, as long as one can find suitable bounds for  $\sfW_2^2(\hat{\mu},\mu)$ and $\sfW_2^2(\hat{\nu},\nu)$. 

\subsection{Literature review}

Statistically, the Brenier map can be interpreted as a \textit{multivariate quantile function} for the output marginal $\nu$, where the input marginal $\mu$ serves as a (known) reference distribution \cite{chernozhukov2017monge,hallin2021distribution,hallin2024multivariate}. Those references establish various structural properties of transport-based multivariate quantiles. For such an application, the input marginal $\mu$ is known; even in such cases, however, computing suitable estimates of the Brenier map often entails discretizing $\mu$ (cf. \cite{ghosal2022multivariate}). A simple way to do so is to generate a sample from $\mu$ and use the empirical distribution. 

Quantitative stability of Brenier maps of the form (\ref{eq: stability one-marginal}) has been extensively studied. See \cite{letrouit2025quantitative} for a recent survey. One of the earliest results is due to \cite{gigli2011on}. \cite{merigot2020quantitative,delalande2023quantitative} established stability bounds of the form (\ref{eq: stability one-marginal}) with $q=2/15$ and $1/6$, respectively, under suitable assumptions on the input marginal and compactness of the supports. Indeed, their bounds hold with $\sfW_2$  replaced by $\sfW_1$. See also \cite{letrouit2026gluing,cazelles2026statistical} for extensions.
More recently, \cite{merigot2026sharp} established the optimal exponent  $q=1/4$ with respect to $\sfW_1$ for compactly supported input marginals with bounded densities. With respect to $\sfW_2$, the optimal exponent $q=1/3$ was established for uniform input marginals on convex bodies in \cite{openai2026sharp} and subsequently extended to more general log-concave input marginals in \cite{letrouit2026sharp,ruan2026potential,wang2026onethird}.
Stronger stability bounds are known to hold under regularity on the Brenier map $T^{\mu,\nu}$. In particular, \cite{merigot2020quantitative} established (\ref{eq: stability one-marginal}) with $q=1/2$ when $T^{\mu,\nu}$ is Lipschitz and the marginals are compactly supported. Under the assumption that the Brenier potential for $(\mu,\nu)$ is strongly convex, in addition to $T^{\mu,\nu}$ being Lipschitz, \cite{manole2024plugin,balakrishnan2026stability} established (\ref{eq: stability one-marginal}) with $q=1$. Importantly, these results do not require regularity of the perturbed output marginal $\hat{\nu}$, which may be discrete. Other forms of stability bounds for Brenier potentials involving (semi)dual objectives were established in the statistics literature; cf. \cite{hutter2021minimax,ghosal2022multivariate, manole2024plugin,divol2025optimal}. Those references concern statistical estimation of the Brenier map and establish rates of convergence under various settings, though they do not cover empirical entropic maps.  

The entropic map with a vanishing regularization parameter was considered by \cite{pooladian2021entropic} to estimate the (unregularized) Brenier map. Suppose that $\mu,\nu$ admit bounded densities on a common compact set $\calX$, with the density of $\nu$ bounded away from zero. Suppose further that the Brenier potential $\varphi$ is $C^2$, $\alpha$-strongly convex and $\beta$-smooth, and its convex conjugate satisfies $\varphi^*\in C^{s+1}(\calX)$ for some $s>1$. Under these assumptions, Theorem~3 in \cite{pooladian2021entropic} shows that, with $\bar{s}=\min \{ s, 3 \}$ and $\varepsilon_n\asymp n^{-1/(d+\bar{s}+1)}$,
\[
\mathbb{E}\big[
\|T_{\varepsilon_n}^{\hat{\mu}_n,\hat{\nu}_n}
-T^{\mu,\nu}\|_{L^2(\mu)}^2
\big]
\lesssim
(1+I_0(\mu,\nu))
n^{-\frac{\bar{s}+1}{2(d+\bar{s}+1)}}\log n,
\]
where $I_0(\mu,\nu)$ denotes the integrated Fisher information along the Wasserstein geodesic connecting $\mu$ and $\nu$. Here, $\hat{\mu}_n,\hat{\nu}_n$ are the empirical distributions for $\mu,\nu$, respectively, based on independent samples of size $n$ from $\mu,\nu$. The resulting rate is at best $O(n^{-2/(d+4)}\log n)$, which is slower than $n^{-2/d}$. Their analysis relies on a Laplace approximation exploiting higher-order smoothness of $\varphi^*$, which significantly differs from ours; see Remark \ref{rem: PNW21} for more details.  

Stability of entropic maps with fixed $\mu$ and varying $\nu$ was taken up by \cite{divol2025tight}. Suppose that $\mu,\nu,\hat{\nu}$ have finite second moments. Theorem~3.1 in \cite{divol2025tight} shows that, if the entropic map $T_\varepsilon^{\mu,\nu}$ and the backward map $T_\varepsilon^{\nu,\mu}$ are (globally) Lipschitz on $\R^d$, with Lipschitz constants $\Lip (T_\varepsilon^{\mu,\nu}), \Lip(T_\varepsilon^{\nu,\mu})$, respectively, then 
\begin{equation}
\| T_\varepsilon^{\mu,\hat{\nu}} - T_\varepsilon^{\mu,\nu} \|_{L^2(\mu)} \le \left ( 1+2 \sqrt{\Lip (T_\varepsilon^{\mu,\nu})\Lip(T_\varepsilon^{\nu,\mu})} \right ) \sfW_2(\nu,\hat{\nu}). 
\label{eq: prior stability entropic}
\end{equation}
If, in addition, the supports of $\mu,\nu$ are contained in $B(0,R)$ for some $R>0$, then one can upper bound each of $\Lip (T_\varepsilon^{\mu,\nu})$ and $\Lip(T_\varepsilon^{\nu,\mu})$ by $R^2/\varepsilon$, which results in the stability bound
\begin{equation}
\| T_\varepsilon^{\mu,\hat{\nu}} - T_\varepsilon^{\mu,\nu} \|_{L^2(\mu)}
\le (1+2R^2/\varepsilon) \sfW_2(\nu,\hat{\nu}).
\label{eq: prior stability entropic compact}
\end{equation}
One can combine this with a bound on the bias $\| T_\varepsilon^{\mu,\nu}-T^{\mu,\nu} \|_{L^2(\mu)}$ to obtain a bound on $\| T_\varepsilon^{\mu,\hat{\nu}} - T^{\mu,\nu} \|_{L^2(\mu)}$. For example, Proposition~4.5 in \cite{carlier2023convergence} shows that, if the Brenier map $T^{\mu,\nu}$ is Lipschitz, then 
\begin{equation}
\| T_\varepsilon^{\mu,\nu} - T^{\mu,\nu} \|_{L^2(\mu)}^2 = O(\varepsilon \log (1/\varepsilon))
\label{eq: bias bound}
\end{equation}
as $\varepsilon \downarrow 0$. 
If one plugs in the empirical distribution $\hat{\nu}_n$ based on an i.i.d. sample of size $n$ from $\nu$ for $\hat{\nu}$, and takes $\varepsilon = \varepsilon_n \downarrow 0$, then combining (\ref{eq: prior stability entropic compact}) and (\ref{eq: bias bound}) yields
\[
\E\big[\| T_{\varepsilon_n}^{\mu,\hat{\nu}_n} - T^{\mu,\nu} \|_{L^2(\mu)}^2\big] = O(\varepsilon_n^{-2}n^{-2/d} + \varepsilon_n \log (1/\varepsilon_n)) 
\]
for $d > 4$. 
Balancing $\varepsilon_n^{-2}n^{-2/d}$ and $\varepsilon_n \log (1/\varepsilon_n)$ results in $O(n^{-2/(3d)}\log n)$ rates, which are however slower than $n^{-2/d}$ and hence suboptimal. 

One situation where one can find \textit{$\varepsilon$-independent} bounds on $\Lip (T_\varepsilon^{\mu,\nu}), \Lip(T_\varepsilon^{\nu,\mu})$ is the case where $\mu,\nu$ are both strongly log-concave, in the sense that $\mu,\nu$ are of the form $d\mu = e^{-V} dx, d\nu = e^{-W} dy$, where $V,W \in C^2(\R^d)$ and their Hessians satisfy $\ell I_d \preceq \nabla^2 V, \nabla^2 W \preceq L I_d$ for some constants $0 < \ell \le L$ (for two symmetric matrices $A,B$, we write $A \preceq B$ if $B-A$ is positive semidefinite). In this case, Theorem~8 in \cite{chewi2023an} shows that both $\Lip (T_\varepsilon^{\mu,\nu})$ and $\Lip(T_\varepsilon^{\nu,\mu})$ can be bounded by $\sqrt{L/\ell}$.
Combining (\ref{eq: prior stability entropic}) and Remark 3.10 in \cite{malamut2025convergence}, and choosing $\varepsilon_n \downarrow 0$ fast enough that $\varepsilon_n = O(n^{-2/d})$, one obtains $\E[\| T_{\varepsilon_n}^{\mu,\hat{\nu}_n} - T^{\mu,\nu} \|_{L^2(\mu)}^2] = O(n^{-2/d})$ in $d > 4$. 
However, the preceding strongly log-concave setting presumes twice continuous differentiability of the densities, which would imply higher-order smoothness of the Brenier map (via the Monge--Amp\`{e}re equation) and would allow for faster rates than $n^{-2/d}$. Indeed, under the said strongly log-concave setting, one can construct an estimator for $T^{\mu,\nu}$ that achieves $O(n^{-6/(d+4)})$ rates; see Appendix \ref{sec: log-concave}. The focus of the present paper is on a class of distributions $(\mu,\nu)$ for which the minimax rate stays with $n^{-2/d}$ (cf. Remark \ref{rem: minimax} below), and the strongly log-concave case is outside of our focus. 

Another related result on stability of entropic maps was established by \cite{carlier2024displacement}. Let $\calX,\calY \subset \R^d$ be compact convex sets, and suppose that $\mu,\hat{\mu}$ and $\nu,\hat{\nu}$ are supported in $\calX$ and $\calY$, respectively. Corollary~2.4 in \cite{carlier2024displacement} establishes Lipschitz continuity of the entropic potentials (see Section \ref{sec: preliminaries}), modulo additive constants, in the $C^k$-norm with respect to $\sfW_2$ between the marginals, provided that the ground cost is $C^{k+1}$ for some integer $k\geq 1$. Since the entropic map is given by the gradient of the corresponding entropic potential, their result implies that
\begin{equation}
\|T_\varepsilon^{\hat{\mu},\hat{\nu}}
-T_\varepsilon^{\mu,\nu}\|_{L^2(\mu)}
\le C_\varepsilon \big( \sfW_2(\hat{\mu},\mu)+
\sfW_2(\hat{\nu},\nu) \big),
\label{eq: entropic map stability}
\end{equation}
where the constant $C_\varepsilon$ depends only on $\varepsilon, \calX, \calY$. In fact, \cite{carlier2024displacement} established a version that replaces $\sfW_2$ on the right-hand side with a weaker, dual Sobolev norm. A key distinction here is that the constant $C_\varepsilon$ depends \textit{exponentially} on $1/\varepsilon$, which limits statistical applicability of the result (\ref{eq: entropic map stability}) to estimation of the (unregularized) Brenier map. 

Estimation of the entropic map with \textit{fixed} $\varepsilon$ was addressed by \cite{delbarrio2023an,rigollet2025on,goldfeld2024limit,gonzalezsanz2026potentials}. Those references establish parametric rates and functional central limit theorems for the empirical entropic map (with fixed $\varepsilon$) but do not keep track of the dependence on $\varepsilon$, or their error bounds depend exponentially on $1/\varepsilon$. 

Finally, specializing our stability bound to $(\hat{\mu},\hat{\nu}) = (\mu,\nu)$ yields $\|T_\varepsilon^{\mu,\nu} - T^{\mu,\nu}\|_{L^2(\mu)}^2 \lesssim \varepsilon$. Establishing quantitative bounds on the bias of the entropic map was addressed by \cite{carlier2023convergence,malamut2025convergence}. In particular, \cite{malamut2025convergence} established an $O(\varepsilon)$ bound on the (squared) bias, albeit under different assumptions; see Remark \ref{rem: entropic bias} below for more details. 

\subsection{Organization}
Section \ref{sec: preliminaries} concerns background on optimal transport and entropic optimal transport. Section \ref{sec: main} states the main results. Section \ref{sec: proof} contains all proofs for Section \ref{sec: main}. Two appendices contain auxiliary results. Appendix \ref{sec: one-NN} establishes a stability bound for the one-NN estimator that enables removing the logarithmic factor in Corollary~5 of
\cite{balakrishnan2026stability} when $d>4$. Appendix \ref{sec: log-concave} establishes faster rates of convergence (than $n^{-2/d}$) for estimating the Brenier map for strongly log-concave marginals. 

\subsection{Notation}
Let $\| \cdot \|$ and $\langle \cdot,\cdot \rangle$ denote the standard Euclidean norm and inner product, respectively. Let $B(x,r)$ denote the closed ball in $\R^d$ with center $x$ and radius $r > 0$. For any Borel probability measure $\mu$ on $\R^d$ and any measurable map $f$ from $\R^d$ into a measurable space, let $f_{\#}\mu$ denote the pushforward of $\mu$ under $f$, i.e., $f_{\#}\mu = \mu \circ f^{-1}$. 
For a subset $\calX \subset \R^d$, its interior, closure, boundary, and diameter are denoted by $\inte(\calX), \overline{\calX}$, $\partial \calX$, and $\diam (\calX)$, respectively. For any Borel measure $\mu$ supported in $\calX$ and any measurable map $f: \calX \to \R^d$, we denote $\| f \|_{L^2(\mu)} = (\int \|f\|^2 \, d\mu)^{1/2}$. We use $\lesssim_\xi$ to denote an inequality that holds up to a constant depending only on $\xi$; the subscript is dropped when the constant is universal. We write $a \asymp_\xi b$ if $a \lesssim_\xi b$ and $b \lesssim_\xi a$.

\section{Preliminaries}
\label{sec: preliminaries}

\subsection{Optimal transport}

We first review optimal transport and Brenier maps. See, e.g., \cite{villani2009optimal,santambrogio2015optimal} for details. 
Let $\mu,\nu$ be Borel probability measures on $\R^d$ with finite second moments. Recall the quadratic optimal transport problem (\ref{eq: W2}), which, upon expanding the square, is equivalent to
\begin{equation}
\sup_{\pi \in \Pi(\mu,\nu)} \int \langle x,y\rangle \, d\pi(x,y). 
\label{eq: inner product}
\end{equation}
When $\mu$ is absolutely continuous, the problem (\ref{eq: inner product}) admits a unique optimal solution $\pi_o$ of the form $\pi_o = (id, T)_{\#}\mu$ for a $\mu$-a.e. unique map $T = T^{\mu,\nu}: \R^d \to \R^d$, which we refer to as the Brenier map. 
The Brenier map $T$ corresponds to a convex function $\varphi$, which we refer to as the Brenier potential, such that $T = \nabla \varphi$. Conversely, any map that is the gradient of a convex function and transports $\mu$ onto $\nu$ is the Brenier map. The Brenier potential $\varphi$ is an optimal solution to the semidual problem for (\ref{eq: inner product}), which reads
\[
\inf_{\varphi \in L^1(\mu)} \int \varphi \, d\mu + \int \varphi^* \, d\nu,
\]
where $\varphi^*$ denotes the convex conjugate of $\varphi$, i.e., $\varphi^*(y) = \sup_{x \in \R^d} \{ \langle y,x \rangle - \varphi(x) \}$.

The Wasserstein distance, $\sfW_2 (\mu,\nu)$, is defined by the square root of twice the optimal value in (\ref{eq: W2}), i.e.,
\[
\sfW_2 (\mu,\nu) = \left ( \inf_{\pi \in \Pi(\mu,\nu)} \int \|x-y\|^2 \, d\pi(x,y) \right )^{1/2},
\]
which defines a metric on the space of Borel probability measures on $\R^d$ with finite second moments. 

\subsection{Entropic optimal transport}
Suppose that $\mu,\nu$ are compactly supported. The entropic optimal transport problem corresponding to (\ref{eq: inner product}) is 
\begin{equation}
\sup_{\pi \in \Pi(\mu,\nu)} \int \langle x,y \rangle \, d\pi(x,y) - \varepsilon \sfKL (\pi \| \mu \otimes \nu),
\label{eq: inner product entropic}
\end{equation}
where $\varepsilon > 0$ is a regularization parameter. The problem (\ref{eq: inner product entropic}) is equivalent to (\ref{eq: EOT}) and admits a unique optimal solution $\pi_\varepsilon$, which we call the \textit{entropic optimal coupling}. It has a density with respect to $\mu \otimes \nu$ of the form
\[
\frac{d \pi_\varepsilon}{d \mu \otimes \nu}(x,y) = e^{(\langle x,y \rangle - \varphi_\varepsilon(x) - \psi_\varepsilon(y))/\varepsilon},
\]
where the two functions $(\varphi_\varepsilon,\psi_\varepsilon)$, which we call \textit{entropic potentials}, solve the dual problem
\begin{equation}
\inf_{(\varphi,\psi) \in L^1(\mu) \times L^1(\nu)} \int \varphi \, d\mu + \int \psi \, d\nu + \varepsilon \iint e^{(\langle x,y \rangle - \varphi(x) - \psi(y))/\varepsilon} \, d\mu(x) d\nu(y) - \varepsilon. 
\label{eq: dual}
\end{equation}
The entropic potentials are a.e. unique up to an additive constant and are characterized as solutions to the \textit{Schr\"{o}dinger system},
\begin{equation}
\begin{split}
\varphi (x) &= \varepsilon \log \int e^{(\langle x,y \rangle - \psi(y))/\varepsilon} \,d\nu(y), \ \text{$\mu$-a.e. $x$}, \\
\psi (y) &= \varepsilon \log \int e^{(\langle x,y \rangle - \varphi(x))/\varepsilon} \,d\mu(x), \ \text{$\nu$-a.e. $y$}.
\end{split}
\label{eq: schrodinger}
\end{equation}
See, e.g., \cite{nutz2021introduction}. 
Under the compact support assumption, one can choose a version of the entropic potentials $(\varphi_\varepsilon,\psi_\varepsilon)$ that are bounded on the respective supports of $\mu,\nu$, and the Schr\"{o}dinger system allows $(\varphi_\varepsilon,\psi_\varepsilon)$ to extend to smooth functions on $\R^d$ (cf. Proposition~1 in \cite{mena2019statistical}). We will always choose such smooth versions of entropic potentials. 
The Sinkhorn algorithm iteratively solves the Schr\"{o}dinger system. Since the Schr\"{o}dinger system (\ref{eq: schrodinger}) corresponds to the Euler--Lagrange equation for the dual objective in (\ref{eq: dual}), the Sinkhorn algorithm can be seen as block coordinate descent.

The entropic map $T^{\mu,\nu}_\varepsilon$ is defined by $T^{\mu,\nu}_\varepsilon (x) = \E_{(X,Y) \sim \pi_\varepsilon}[Y \mid X=x]$. For $(X,Y) \sim \pi_\varepsilon$, the conditional distribution of $Y$ given $X$, denoted by $\kappa_x^\varepsilon$, admits a density with respect to $\nu$ as
\[
\frac{d\kappa_x^\varepsilon}{d\nu}(y) = e^{(\langle x,y \rangle-\varphi_\varepsilon(x)-\psi_\varepsilon(y))/\varepsilon} = \frac{e^{(\langle x,y \rangle - \psi_{\varepsilon}(y))/\varepsilon}}{\int e^{(\langle x,y' \rangle - \psi_{\varepsilon}(y'))/\varepsilon} \, d\nu(y') }. 
\]
The right-hand side gives an extension of the conditional distribution to $x \in \R^d$. 
Using the Schr\"{o}dinger system, one can see that 
\[
T^{\mu,\nu}_\varepsilon(x) = \nabla \varphi_\varepsilon (x),
\]
where the right-hand side gives a smooth extension of the entropic map to $\R^d$. The Hessian of $\varphi_\varepsilon$, $\nabla^2 \varphi_\varepsilon$, agrees with $\varepsilon^{-1}$ times the covariance matrix for $\kappa_x^\varepsilon$, i.e.,
\[
\nabla^2 \varphi_\varepsilon(x)  = \varepsilon^{-1}\Cov_{\kappa_x^\varepsilon}(Y),
\]
which shows that $\varphi_\varepsilon$ is convex \cite{chewi2023an}. As such, the entropic map is given by the gradient of a convex function.

\section{Main results}
\label{sec: main}

\subsection{Stability bounds}

We first state assumptions on the marginals. For empirical estimation, they concern the population marginals only. We discuss Assumption \ref{asmp: standing} after stating the main stability result. 
\begin{assumption}
\label{asmp: standing}
We fix the input marginal $\mu$ with support $\calX \subset \R^d$, which is a convex body (i.e., a compact convex set with nonempty interior). It satisfies a doubling condition: for some $D_0 < \infty$,
\begin{equation}
\mu(B(x,2r)) \le D_0 \mu(B(x,r)), \ x \in \calX, r>0.
\label{eq: doubling}
\end{equation}
The output marginal $\nu$ is given by $\nu = T_{\#}\mu$ for some measurable map $T: \calX \to \R^d$. There corresponds a convex function $\varphi: \calX \to \R$ such that
\begin{equation}
\frac{\alpha}{2} \|x-z\|^2 \le \varphi(x) - \varphi(z) - \langle T(z),x-z \rangle \le \frac{\beta}{2} \|x-z\|^2, \ x,z \in \calX,
\label{eq: smoothness}
\end{equation}
for some constants $0 < \alpha \le \beta$. Let $\calY$ denote the support of $\nu$. 
\end{assumption}

Under Assumption \ref{asmp: standing}, we establish a deterministic stability bound for the entropic map, as announced in the introduction. The proof of Theorem~\ref{thm: stability} below can be found in Section \ref{sec: proof}.  

\begin{theorem}[Stability of entropic maps]
\label{thm: stability}
Suppose that Assumption \ref{asmp: standing} holds. 
Let $\hat{\mu},\hat{\nu}$ be Borel probability measures on $\R^d$ such that $\hat{\mu}(\calX) = \hat{\nu}(\calY) = 1$. For a given $\varepsilon > 0$, let $\hat{T}_\varepsilon = T^{\hat{\mu},\hat{\nu}}_\varepsilon$ be the entropic map for $(\hat{\mu},\hat{\nu})$. Then,
\[
\| \hat{T}_\varepsilon - T \|_{L^2(\mu)}^2 \lesssim_{\xi} \sfW_2^2(\hat{\mu},\mu) + \sfW_2^2(\hat{\nu},\nu) + \varepsilon,
\]
where $\xi=(d,\alpha,\beta,D_0)$. 
\end{theorem}

As discussed in the introduction, we first find a bound on $\|\hat{T}_\varepsilon - T\|_{L^2(\hat{\mu})}^2$ and then replace the $L^2(\hat{\mu})$-norm with $L^2(\mu)$. The latter step relies on the doubling condition (\ref{eq: doubling}). 

We now leave a few remarks on Assumption \ref{asmp: standing}. 

\begin{remark}[Doubling condition] 
The doubling condition (\ref{eq: doubling}) forces the support of $\mu$ to be bounded. Indeed, if $\calX$ were unbounded, then we could find a sequence $x_n\in\calX$ with $R_n=\|x_n\|\to\infty$. Then,
\[
\mu(B(0,R_n))
\le \mu(B(x_n,2R_n))
\le D_0^2\mu(B(x_n,R_n/2))
\le D_0^2\mu(\{x:\|x\|\ge R_n/2\}),
\]
which is a contradiction as the left-hand side tends to one while the right-hand side tends to zero.

The doubling condition (\ref{eq: doubling}) holds if $\mu$ has a density $p$ on $\calX$ satisfying $0< \ell \le p\le L<\infty$ for some constants $\ell  \le L$. Indeed, by a change of variables,
\[
\mu(B(x,r))
\ge 2^{-d}\int_{B(x,2r)\cap\calX}
p\left(\frac{x+y}{2}\right)\,dy
\ge 2^{-d}\frac{\ell}{L}\mu(B(x,2r)).
\]
As such, (\ref{eq: doubling}) holds with $D_0=2^dL/\ell$.

The doubling condition also allows densities that vanish at the boundary of $\calX$. For example, suppose that $p=f^\gamma$ for some nonnegative concave function $f$ on $\calX$ and $\gamma>0$. By concavity of $f$,
\[
p\left(\frac{x+y}{2}\right)
\ge \left(\frac{f(x)+f(y)}{2}\right)^\gamma
\ge 2^{-\gamma}p(y).
\]
The preceding argument then yields (\ref{eq: doubling}) with $D_0=2^{d+\gamma}$. This includes, for example, densities proportional to $\operatorname{dist}(x,\partial\calX)^\gamma$, since the distance to the boundary is concave on a convex body.

The doubling condition does not require absolute continuity
of $\mu$. 
Consider $\mu_0$ to be the distribution of $\sum_{k=1}^\infty 3^{-k}U_k$,
where $U_1,U_2,\ldots$ are i.i.d.\ with
$\Prob(U_k=0)=\Prob(U_k=2)=1/4$ and
$\Prob(U_k=1)=1/2$ (cf. Section 2.1 in \cite{garnett2010doubling}).
The measure $\mu_0$ satisfies the doubling condition with support $[0,1]$, while $\mu_0$ is singular with respect to the Lebesgue measure.
The product measure $\mu=\mu_0^{\otimes d}$ is singular with support $[0,1]^d$ and satisfies the doubling condition. 

Finally, the input marginal $\mu$ often serves as a reference distribution, and one of the popular choices for $\mu$ is the \textit{spherical uniform distribution} \cite{chernozhukov2017monge,hallin2021distribution}, which is defined by the density
\[
p(x) = \frac{c_d}{\|x\|^{d-1}} \mathbbm{1}_{B(0,1)}(x),
\]
where $c_d$ is the normalizing constant. Alternatively, a uniform spherical vector $X$ can be generated by first generating its radius $\|X\| \sim \mathsf{Unif} [0,1]$ and then independently generating its direction $\frac{X}{\|X\|} \sim \mathsf{Unif} (\mathbb{S}^{d-1})$, where $\mathbb{S}^{d-1} = \{ x \in \R^d : \|x\|=1 \}$. We shall verify that the spherical uniform distribution satisfies the doubling condition (\ref{eq: doubling}). 

\begin{lemma}
\label{lem: spherical uniform}
The spherical uniform distribution satisfies the doubling condition (\ref{eq: doubling}) with $D_0 \lesssim_d 1$. 
\end{lemma}

The proof of the lemma can be found in Section \ref{sec: auxiliary}. 
\end{remark}

\begin{remark}[Condition (\ref{eq: smoothness})]
Condition (\ref{eq: smoothness}) is analogous to assumptions \textbf{A1}($\alpha$) and \textbf{A2}($\beta$) in \cite{balakrishnan2026stability}. 
Condition (\ref{eq: smoothness}) implies that $\varphi$ is differentiable on $\inte (\calX)$ with $T = \nabla \varphi$ on $\inte (\calX)$. As such, if $\mu$ is absolutely continuous (so that it charges zero mass to $\partial \calX$), then $T = T^{\mu,\nu}$. 
Condition (\ref{eq: smoothness}) holds if $(\mu,\nu)$ admits a differentiable Brenier potential that is $\alpha$-strongly convex and $\beta$-smooth. Similar to various previous works on Brenier map estimation (cf. \cite{hutter2021minimax,manole2024plugin,balakrishnan2026stability,pooladian2021entropic}), instead of making assumptions on the marginals that guarantee such Brenier potentials, we fix the input marginal $\mu$, \textit{model} the output marginal $\nu$ by $\nu = T_{\#}\mu$, and directly make assumptions on the map $T$. Statistically, it is rather natural to directly assume regularity (e.g., smoothness or shape constraints) on the object of interest (e.g., the conditional mean of the response variable given the covariate), instead of imposing conditions on the data distribution that guarantee the said regularity. 
\end{remark}

\begin{remark}[On the support $\calX$]
In addition to being (compact and) convex, we assume that $\calX$ has nonempty interior, which guarantees that the map $T$ is $\beta$-Lipschitz on $\calX$ under (\ref{eq: smoothness}), as the next lemma verifies. 
\begin{lemma}
\label{lem: lipschitz}
Suppose that $\calX$ is convex with nonempty interior, and that a map $T: \calX \to \R^d$ corresponds to a convex function $\varphi: \calX \to \R$ satisfying 
$0 \le \varphi(x) - \varphi(z) - \langle T(z),x-z \rangle \le (\beta/2) \|x-z\|^2$ for all $x,z \in \calX$
for some $\beta > 0$. Then $T$ is $\beta$-Lipschitz. 
\end{lemma}
See Section \ref{sec: auxiliary} for the proof. The assumption that $\calX$ has nonempty interior is used only to guarantee that $T$ is $\beta$-Lipschitz and can be dispensed with if one directly assumes that $T$ is $\beta$-Lipschitz. If one does not require the support $\calX$ to have nonempty interior, then the doubling condition (\ref{eq: doubling}) can be satisfied for distributions supported in lower-dimensional manifolds. 
\end{remark}

\subsection{Error bounds for empirical entropic maps}
We now specialize Theorem~\ref{thm: stability} to empirical entropic maps. 
Let $X_1,\dots,X_n \stackrel{\text{i.i.d.}}{\sim} \mu$ and $Y_1,\dots,Y_m \stackrel{\text{i.i.d.}}{\sim} \nu$ be independent samples. We assume $n,m \ge 2$.  Consider the empirical distributions
\[
\hat{\mu}_n=\frac1n\sum_{i=1}^n\delta_{X_i},
\quad
\hat{\nu}_m=\frac1m\sum_{j=1}^m\delta_{Y_j}.
\]
Theorem~\ref{thm: stability}, combined with Theorem~1 in \cite{fournier2015on} (observe that $\diam (\calY) \le \beta \diam (\calX)$), directly yields error bounds for the empirical entropic map, where we plug in the empirical distributions. 

\begin{corollary}[Empirical error bounds]
\label{cor: empirical}
Let
\[
r_d(n)=
\begin{cases}
n^{-1/2},&d<4,\\
n^{-1/2}\log n,&d=4,\\
n^{-2/d},&d>4.
\end{cases}
\]
Under Assumption \ref{asmp: standing}, we have
\[
\E\big[ \|T_\varepsilon^{\hat{\mu}_n,\hat{\nu}_m} - T\|_{L^2(\mu)}^2\big] \lesssim_{\xi'} r_d(n) + r_d(m) + \varepsilon,
\]
where $\xi' = (d,\alpha,\beta,D_0,\diam(\calX))$. In particular, when $n=m, d > 4$, and $\varepsilon \lesssim n^{-2/d}$, we have 
\[
\E\big[ \|T_\varepsilon^{\hat{\mu}_n,\hat{\nu}_n} - T\|_{L^2(\mu)}^2\big]  \lesssim_{\xi'} n^{-2/d}.
\]
\end{corollary}

We consider error bounds that take into account early stopping of the Sinkhorn algorithm, similar to Theorem~7 in \cite{pooladian2021entropic}.
The Sinkhorn algorithm iteratively solves the Schr\"{o}dinger system, which reads as follows. Initialize $\varphi^{[0]}=0$. For $k \ge 1$, update the potentials as
\[
\begin{split}
\psi^{[k]}(y)
&=\varepsilon\log\int
e^{(\langle x,y\rangle-\varphi^{[k-1]}(x))/\varepsilon}
\,d\hat{\mu}_n(x),\\
\varphi^{[k]}(x)
&=\varepsilon\log\int
e^{(\langle x,y\rangle-\psi^{[k]}(y))/\varepsilon}
\,d\hat{\nu}_m(y).
\end{split}
\]
The empirical entropic map after $k$ Sinkhorn iterations is
\[
\hat{T}_{\varepsilon}^{[k]}(x)
=\nabla\varphi^{[k]}(x)
=\frac{\sum_{j=1}^mY_j
e^{(\langle x,Y_j\rangle-\psi^{[k]}(Y_j))/\varepsilon}}
{\sum_{j=1}^m
e^{(\langle x,Y_j\rangle-\psi^{[k]}(Y_j))/\varepsilon}}.
\]
Define the probability measure
\[
d\hat{\mu}_n^{[k]}(x)
=e^{(\varphi^{[k]}(x)-\varphi^{[k-1]}(x))/\varepsilon}
\,d\hat{\mu}_n(x),
\]
which agrees with the first marginal of 
\[
e^{(\langle x,y \rangle - \varphi^{[k-1]}(x) - \psi^{[k]}(y))/\varepsilon} \, d(\hat{\mu}_n \otimes \hat{\nu}_m).
\]
Let $\TV$ denote the total variation distance between probability measures. For Borel probability measures $P,Q$ on a Polish metric space, $\TV(P,Q)$ is defined by 
\[
\TV(P,Q) = \sup_{A} |P(A)-Q(A)|,
\]
which admits a few other useful representations,
\[
\TV(P,Q) = \frac{1}{2} \int \left| \frac{dP}{dR} - \frac{dQ}{dR} \right | \, dR = \frac{1}{2} \sup_{|f| \le 1} \left | \int f \, d(P-Q) \right | = \inf_{X \sim P, Y \sim Q} \Prob(X \ne Y),  
\]
where we assume $P,Q \ll R$ for some $\sigma$-finite measure $R$ in the first equality. 
The proof of the following proposition can be found in Section \ref{sec: proof}. 

\begin{proposition}[Early stopping of the Sinkhorn algorithm]
\label{prop: sinkhorn}
Suppose that Assumption \ref{asmp: standing} holds. For every $\varepsilon>0$ and $k\ge1$,
\begin{equation}
\|\hat{T}_{\varepsilon}^{[k]}-T\|_{L^2(\mu)}^2 \lesssim_{\xi}
\sfW_2^2(\hat{\mu}_n,\mu)
+\sfW_2^2(\hat{\nu}_m,\nu)
+\varepsilon+
\diam(\calX)^2 \TV (\hat{\mu}_n^{[k]},\hat{\mu}_n).
\label{eq: early stopping}
\end{equation}
Furthermore,
\begin{equation}
\TV (\hat{\mu}_n^{[k]},\hat{\mu}_n) \le
\frac{8\diam(\calX)
\diam(\calY)}
{\varepsilon k}, \quad k \ge 2.
\end{equation}
Consequently, for $0<\tau<1$, the stopping rule
\[
K_\tau=\inf\{k\ge1:\TV (\hat{\mu}_n^{[k]},\hat{\mu}_n)\le\tau\}
\]
satisfies
\[
K_\tau\le 2+\frac{8\diam(\calX)\diam(\calY)}{\varepsilon\tau}.
\]
\end{proposition}

As in the proof of Theorem~7 in \cite{pooladian2021entropic}, we use the observation that $\hat{T}_\varepsilon^{[k]}$ corresponds to the entropic map for $(\hat{\mu}_n^{[k]},\hat{\nu}_m)$. The stability result from Theorem~\ref{thm: stability} gives a bound $\lesssim_{\xi} \sfW_2^2(\hat{\mu}_n^{[k]},\mu) + \sfW_2^2(\hat{\nu}_m,\nu) + \varepsilon$. Combining $\sfW_2(\hat{\mu}_n^{[k]},\mu) \le \sfW_2(\hat{\mu}_n^{[k]},\hat{\mu}_n) + \sfW_2(\hat{\mu}_n,\mu)$ and $\sfW_2^2(\hat{\mu}_n^{[k]},\hat{\mu}_n) \le \diam (\calX)^2\TV(\hat{\mu}_n^{[k]},\hat{\mu}_n)$ (cf. Lemma~\ref{lem: W2-TV}), we obtain (\ref{eq: early stopping}). The second result follows by combining monotonicity of $\TV(\hat{\mu}_n^{[k]},\hat{\mu}_n)$ in $k$, Lemma~2 in \cite{altschuler2017near}, and an induction argument. 

The following corollary follows directly from the preceding proposition, combined with Theorem~1 in \cite{fournier2015on}   and the observation that each Sinkhorn iteration incurs $O(nm)$ arithmetic operations. Recall $\xi' = (d,\alpha,\beta,D_0,\diam (\calX))$. 

\begin{corollary}[Empirical error bounds with early stopping]
\label{cor: sinkhorn}
Under Assumption \ref{asmp: standing}, we have
\[
\E\big[
\|\hat{T}_{\varepsilon}^{[K_\tau]}-T\|_{L^2(\mu)}^2
\big]
\lesssim_{\xi'}
r_d(n)+r_d(m)+\varepsilon+\tau.
\]
The estimator can be computed in
\[
O\left(nm\left(1+\frac{1}{\varepsilon\tau}\right)\right)
\]
arithmetic operations.
In particular, when $n=m$, $d>4$, and $\varepsilon\asymp\tau\asymp n^{-2/d}$, 
we have
\[
\E\big[
\|\hat{T}_{\varepsilon}^{[K_\tau]}-T\|_{L^2(\mu)}^2
\big]\lesssim_{\xi'} n^{-2/d}
\]
with computational complexity $O(n^{2+4/d})$. 
\end{corollary}

\begin{remark}[Minimax lower bound]
\label{rem: minimax}
Suppose that $d \ge 3, m=n$ and $\calX=[0,1]^d$. For given $D_0 \ge 2^d$ and $0 < \alpha < \beta$, consider the class of distributions $(\mu,\nu) = (\mu,T_{\#}\mu)$ with $\spt(\mu) = [0,1]^d$ for which $\mu$ satisfies the doubling condition (\ref{eq: doubling}) and the map $T$ satisfies the two-sided bounds (\ref{eq: smoothness}). Under this setting, Theorem~2 in \cite{hutter2021minimax} directly implies 
\[
\inf_{\hat{T}} \sup_{(\mu,\nu)} \E\big[\|\hat{T}-T\|_{L^2(\mu)}^2\big] \gtrsim_{d,\alpha,\beta} n^{-2/d},
\]
where the infimum is taken over all estimators based on $X_1,\dots,X_n,Y_1,\dots,Y_n$, and the supremum is taken over the said class of distributions.\footnote{The lower-bound proof of Theorem~2 in \cite{hutter2021minimax} fixes $\mu$ to be $\mathsf{Unif}[0,1]^d$, which satisfies the doubling condition (\ref{eq: doubling}) with $D_0 = 2^d$.} Our estimator $\hat{T}_{\varepsilon}^{[K_\tau]}$ achieves the minimax rate $n^{-2/d}$ in $d > 4$.
\end{remark}

\begin{remark}[Comparison with the one-NN estimator \cite{manole2024plugin,balakrishnan2026stability}]
\label{rem: one-NN}
\cite{manole2024plugin,balakrishnan2026stability} considered the one-NN estimator $\hat{T}_{\mathrm{NN}}$, reviewed in Appendix \ref{sec: one-NN}. Corollary~5 in \cite{balakrishnan2026stability} establishes
\[
\E\big [ \| \hat{T}_{\mathrm{NN}} - T \|_{L^2(\mu)}^2\big] = O((n^{-2/d}+m^{-2/d})\log n)
\]
for $d > 4$. Indeed, under the doubling condition, one can remove the $\log n$ factor. Under Assumption \ref{asmp: standing}, Theorem~\ref{thm: one-NN stability} in Appendix \ref{sec: one-NN} establishes 
\[
\| \hat{T}_{\mathrm{NN}} - T \|_{L^2(\mu)}^2 \lesssim_{\alpha,\beta,D_0} \sfW_2^2(\hat{\mu}_n,\mu) + \sfW_2^2(\hat{\nu}_m,\nu),
\]
which readily implies $\E[\| \hat{T}_{\mathrm{NN}} - T \|_{L^2(\mu)}^2] \lesssim_{\xi'} n^{-2/d} + m^{-2/d}$ for $d > 4$. 

One structural difference between the empirical entropic map and the one-NN estimator is that, as discussed in the introduction, the former provides a smooth map given by the gradient of a convex function, while the latter is piecewise constant; Figure \ref{fig: entropic-vs-1nn} depicts such a comparison. In particular, while $T_\varepsilon^{\hat{\mu}_n,\hat{\nu}_m}$ need not be a transport map for $(\hat{\mu}_n,\hat{\nu}_m)$,  it is the Brenier map transporting $\hat{\mu}_n$ onto a biased output $(T_\varepsilon^{\hat{\mu}_n,\hat{\nu}_m})_{\#}\hat{\mu}_n$. Such an interpretation does not carry over to the one-NN estimator; cf. the discussion before Proposition~16 in \cite{manole2024plugin}.

 \begin{figure}[htbp]
    \centering
    \includegraphics[width=0.8\textwidth]{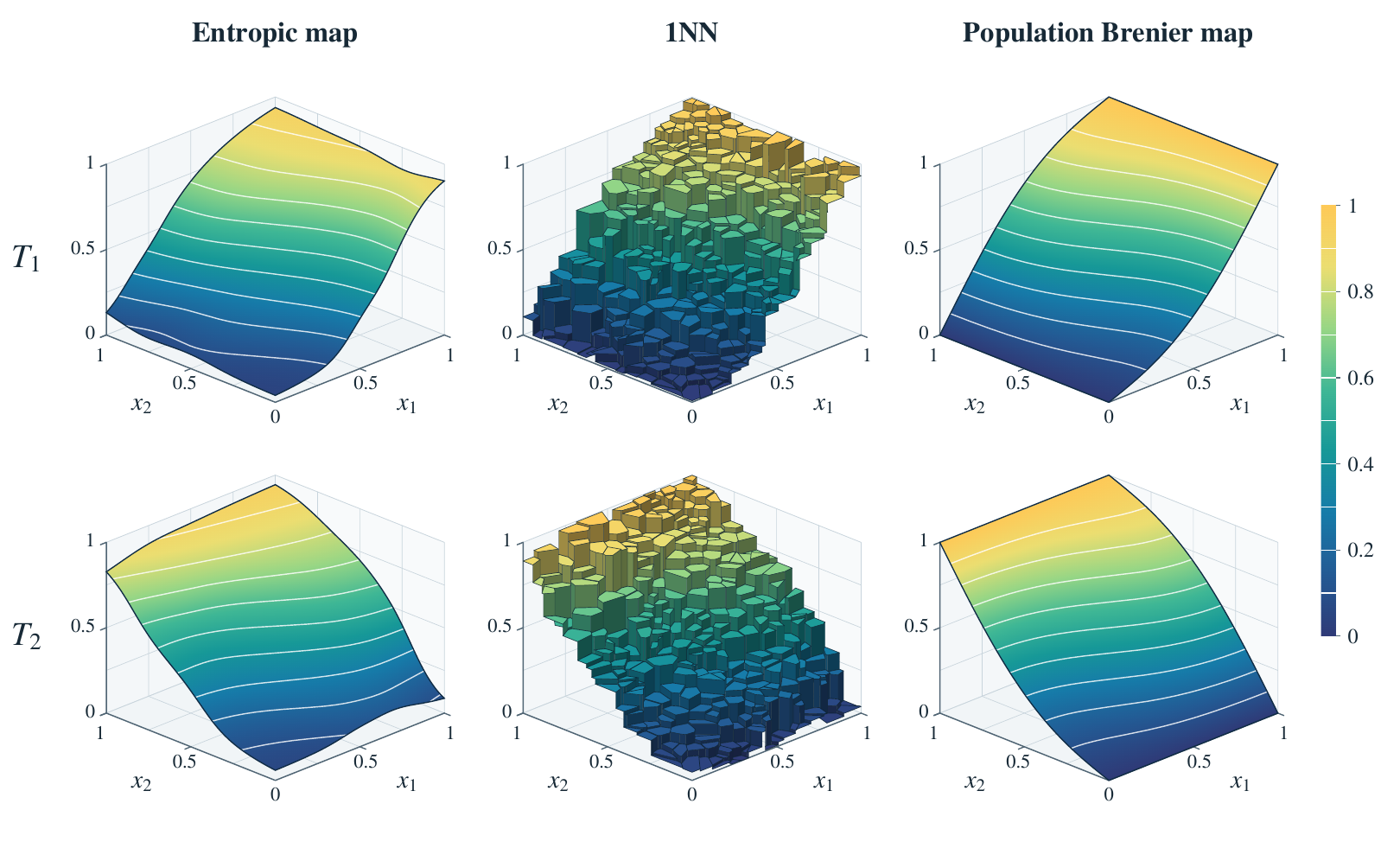}
    \caption{\footnotesize Comparison of the empirical entropic map, one-NN estimate, and population Brenier map. Here $\mu=\mathrm{Unif}([0,1]^2)$
    and $\nu=T_{\#}\mu$, where $T=\nabla\varphi$ with $\varphi(x)=\frac{1}{2}\|x\|^2
        +\frac{0.6}{\pi^2}\cos(\pi x_1)\cos(\pi x_2)$. Both estimates are computed based on $n=m=256$ independent samples from both marginals. The regularization level is set to $\varepsilon=1/64$. }
    \label{fig: entropic-vs-1nn}
\end{figure}
\end{remark}

\begin{remark}[Comparison with \cite{pooladian2021entropic}]
\label{rem: PNW21}
Corollaries \ref{cor: empirical} and \ref{cor: sinkhorn} improve the results of Theorems 3 and 7 in \cite{pooladian2021entropic} (see also the discussion in the introduction). For empirical error bounds, the analysis of \cite{pooladian2021entropic} relies on the variational representation of the relative entropy, Laplace approximations, and empirical process techniques and differs substantially from ours. Of note is that the proof of Theorem~3 in \cite{pooladian2021entropic} separately treats $\| T^{\mu,\hat{\nu}_n}_\varepsilon - T\|_{L^2(\mu)}^2$  and $\|T_\varepsilon^{\hat{\mu}_n,\hat{\nu}_n}-T_\varepsilon^{\mu,\hat{\nu}_n}\|_{L^2(\mu)}^2$, and obtains error bounds $\varepsilon^{1-d/2}(\log n)n^{-1/2}+\varepsilon^{(\bar{s}+1)/2} + \varepsilon^2 I_0(\mu,\nu)$ and $\varepsilon^{-d/2}(\log n)n^{-1/2}$, respectively (see the introduction for $\bar{s}$ and $I_0(\mu,\nu)$; in the notation of \cite{pooladian2021entropic}, $\bar{s}$ corresponds to $\bar{\alpha}$). Provided that $I_0(\mu,\nu) < \infty$, aggregating both error bounds and optimizing with respect to $\varepsilon$ yield $O(n^{-\frac{\bar{s}+1}{2(d+\bar{s}+1)}}\log n)$ rates.
On the other hand, the proof of our deterministic stability bound directly compares the perturbed entropic map with the population Brenier map and enables decoupling the regularization parameter $\varepsilon$ and the sampling errors $\sfW_2^2(\hat{\mu}_n,\mu)$ and $\sfW_2^2(\hat{\nu}_m,\nu)$. 
\end{remark}

\section{Proofs}
\label{sec: proof}

\subsection{Proof of Theorem~\ref{thm: stability}}

Theorem~\ref{thm: stability} follows by combining Propositions \ref{prop: one-sample stability} and \ref{prop: two-sample stability} below, whose proofs are deferred to the following subsections. 
Recall $\xi = (d,\alpha,\beta,D_0)$. 
\begin{proposition}
\label{prop: one-sample stability}
Consider the setting of Theorem~\ref{thm: stability}. Let $\hat{\pi}_\varepsilon$ be the entropic optimal coupling for $(\hat{\mu},\hat{\nu})$. Then,
\[
\E_{(X,Y) \sim \hat{\pi}_\varepsilon}\big[\|Y-T(X)\|^2\big] \lesssim_{d,\alpha,\beta} \sfW_2^2(T_{\#}\hat{\mu},\hat{\nu}) + \varepsilon. 
\]
\end{proposition}
\begin{remark}
By Jensen's inequality, one has $\| \hat{T}_\varepsilon - T \|_{L^2(\hat{\mu})}^2 \le \E_{(X,Y) \sim \hat{\pi}_\varepsilon}[\|Y-T(X)\|^2]$. If $\hat{\mu} = \mu$, then Proposition~\ref{prop: one-sample stability} already implies the conclusion of Theorem~\ref{thm: stability}. Proposition~\ref{prop: two-sample stability} below accounts for replacing the $L^2(\hat{\mu})$-norm with $L^2(\mu)$, for which the doubling condition (\ref{eq: doubling}) plays a key role. 
\end{remark}

\begin{remark}[Entropic bias]
\label{rem: entropic bias}
Specializing Proposition \ref{prop: one-sample stability}
to $(\hat{\mu},\hat{\nu})=(\mu,\nu)$, we obtain
\[
\|T_\varepsilon^{\mu,\nu}-T\|_{L^2(\mu)}^2
\le
\int \|y-T(x)\|^2\,d\pi_\varepsilon(x,y)
\lesssim_{d,\alpha,\beta}\varepsilon,
\]
where $\pi_\varepsilon$ denotes the entropic optimal
coupling for $(\mu,\nu)$. The doubling condition
(\ref{eq: doubling}) is not needed here. Related results were obtained by \cite{carlier2023convergence,malamut2025convergence}.
For compactly supported marginals with a Lipschitz
Brenier map, Proposition 4.5 in
\cite{carlier2023convergence} establishes an
$O(\varepsilon\log(1/\varepsilon))$ bound. Under the assumptions
that the Brenier map is Lipschitz and both marginals are absolutely continuous with
finite differential entropies and finite moments of
order $2+\delta$ for some $\delta>0$ (allowing for
unbounded supports), Remark 3.10 in
\cite{malamut2025convergence} gives an
$O(\varepsilon)$ bound. Our result removes the logarithmic factor in
\cite{carlier2023convergence} under 
strong convexity of the Brenier potential and compactness of the supports,
without imposing absolute continuity or finite
differential entropy on either marginal. Removing the logarithmic factor is achieved by canceling the entropy term in Step 3 of the proof of Proposition \ref{prop: one-sample stability} (see the discussion around (\ref{eq: intermediate bound})).
\end{remark}

\begin{proposition}
\label{prop: two-sample stability}
Consider the setting of Theorem~\ref{thm: stability}. Let $\hat{\pi}_\varepsilon$ be the entropic optimal coupling for $(\hat{\mu},\hat{\nu})$. Then,
\[
\|\hat{T}_\varepsilon - T \|_{L^2(\mu)}^2 \lesssim_{\xi} 
\E_{(X,Y) \sim \hat{\pi}_\varepsilon}\big[\|Y-T(X)\|^2\big] + \sfW_2^2(\hat{\mu},\mu).  
\]
\end{proposition}

Given the preceding propositions, the proof of Theorem~\ref{thm: stability} is immediate.

\begin{proof}[Proof of Theorem~\ref{thm: stability}]
Combining Propositions \ref{prop: one-sample stability} and \ref{prop: two-sample stability}, we have 
\[
\|\hat{T}_\varepsilon - T \|_{L^2(\mu)}^2 \lesssim_{\xi} \sfW_2^2(T_{\#}\hat{\mu},\hat{\nu}) +\sfW_2^2(\hat{\mu},\mu) +  \varepsilon.
\]
The final claim follows by $\sfW_2(T_{\#}\hat{\mu},\hat{\nu}) \le \sfW_2(T_{\#}\hat{\mu},\nu) + \sfW_2(\nu,\hat{\nu})$ and $\sfW_2(T_{\#}\hat{\mu},\nu)=\sfW_2(T_{\#}\hat{\mu},T_{\#}\mu) \le \beta \sfW_2(\hat{\mu},\mu)$. The final inequality is due to the fact that $T$ is $\beta$-Lipschitz. 
\end{proof}

\subsection{Proof of Proposition~\ref{prop: one-sample stability}}

Let $\hat{\kappa}_x^\varepsilon$ denote the conditional distribution of $Y$ given $X$ when $(X,Y) \sim \hat{\pi}_\varepsilon$, i.e., $d \hat{\pi}_\varepsilon (x,y)= d\hat{\kappa}_x^\varepsilon(y) d\hat{\mu}(x)$. Set 
\[
\hat{\gamma} = T_{\#}\hat{\mu}.
\]
In what follows, for notational simplicity, we occasionally omit the dependence on $\varepsilon$. 

\medskip

\underline{Step 1} (Preliminaries). 
We first observe from the lower inequality in (\ref{eq: smoothness}) that
\[
\langle T(x) - T(z), x-z \rangle \ge \alpha \|x-z\|^2, \ x,z \in \calX.
\]
The upper inequality in (\ref{eq: smoothness}) implies that $T$ is $\beta$-Lipschitz (cf. Lemma~\ref{lem: lipschitz}), so that
\[
\alpha \| x-z \| \le \|T(x)-T(z) \| \le \beta \|x-z\|, \ x,z \in \calX.
\]
As such,  $T$ is injective on $\calX$, and its inverse $S:=T^{-1}: T(\calX) \to \calX$ is $1/\alpha$-Lipschitz. Since $\nu = T_{\#}\mu$ by construction and $\calX$ is compact, we have $T(\calX) = \calY$. 
Likewise, we have $\spt(\hat{\gamma}) = T(\spt(\hat{\mu})) \subset T(\calX)$. We conclude that 
\begin{equation}
S_{\#}\nu = \mu, \quad S_{\#}\hat{\gamma} = \hat{\mu}. 
\label{eq: inverse}
\end{equation}

Now, define the \textit{gap function} 
\begin{equation}
B_{\varphi}(x,y) = \varphi(x) - \varphi(S(y)) - \langle y,x-S(y) \rangle, \ x \in \calX, y \in \calY. 
\label{eq: duality gap}
\end{equation}
Condition (\ref{eq: smoothness}) guarantees that 
\begin{equation}
\frac{\alpha}{2\beta^2}\| T(x) - y \|^2 \le B_\varphi(x,y) \le \frac{\beta}{2\alpha^2} \|T(x) - y \|^2. 
\label{eq: bregman}
\end{equation}
Since 
\[
B_\varphi(x,y) + \langle x,y \rangle = \varphi(x) + \left (  \langle y,S(y) \rangle - \varphi (S(y)) \right),
\]
where $\varphi(x)$ is a function of $x$ only, while $\langle y,S(y) \rangle - \varphi (S(y))$ is a function of $y$ only,  
we see that
\begin{equation}
\hat{\pi}_\varepsilon \in \argmin_{\pi \in \Pi(\hat{\mu},\hat{\nu})} \int B_\varphi \, d\pi + \varepsilon \sfKL(\pi \| \hat{\mu} \otimes \hat{\nu}). 
\label{eq: EOT with bregman cost}
\end{equation}

\underline{Step 2}. From the estimate in (\ref{eq: bregman}), combined with the characterization (\ref{eq: EOT with bregman cost}), we have 
\begin{equation}
\begin{split}
&\frac{\alpha}{2\beta^2} \int \| T(x) - y \|^2 \, d\hat{\pi}_\varepsilon(x,y) + \varepsilon \sfKL(\hat{\pi}_\varepsilon \| \hat{\mu}\otimes \hat{\nu}) \\
&\le \int B_\varphi \, d\hat{\pi}_\varepsilon + \varepsilon \sfKL(\hat{\pi}_\varepsilon \| \hat{\mu} \otimes \hat{\nu}) \\
&=\inf_{\pi \in \Pi(\hat{\mu},\hat{\nu})} \left ( \int B_\varphi \, d\pi + \varepsilon  \sfKL(\pi \| \hat{\mu} \otimes \hat{\nu}) \right ) \\
&\le \inf_{\pi \in \Pi(\hat{\mu},\hat{\nu})} \left ( \frac{\beta}{2\alpha^2} \int \|T(x) - y \|^2 \, d\pi(x,y) + \varepsilon  \sfKL(\pi \| \hat{\mu} \otimes \hat{\nu}) \right ).
\end{split}
\label{eq: basic inequality}
\end{equation}
We will find a coupling for $(\hat{\mu},\hat{\nu})$ that provides suitable bounds on $\int \|T(x) - y \|^2 \, d\pi(x,y)$ and $\sfKL(\pi \| \hat{\mu} \otimes \hat{\nu})$.

Let $(U,\tilde{Y})$ be an optimal coupling for $\sfW_2(\hat{\gamma},\hat{\nu})$, so that $\E[\|U-\tilde{Y}\|^2] = \sfW_2^2(\hat{\gamma},\hat{\nu})$. Let $X = S(U)$, which follows $\hat{\mu}$ by (\ref{eq: inverse}). By construction, $U = T(X)$, and 
\[
\E[\|T(X)-\tilde{Y}\|^2] = \sfW_2^2(\hat{\gamma},\hat{\nu}).
\]
The coupling $(X,\tilde{Y})$ need not have finite KL divergence with respect to $\hat{\mu} \otimes \hat{\nu}$, so that we modify $\tilde{Y}$ as follows, inspired by the block approximation scheme from \cite{carlier2017convergence,carlier2023convergence}.

Let $h > 0$ be determined below. Partition $\R^d$ into half-open cubes $Q_j = h (j + [0,1)^d)$ for $j \in \mathbb{Z}^d$. Set
\[
J(y) = \lfloor y/h \rfloor, \ y \in \R^d, \ p_j = \hat{\nu}(Q_j), \ j \in \mathbb{Z}^d,
\]
where we apply the floor function $\lfloor \cdot \rfloor$ coordinatewise. Observe that $J(\tilde{Y}) = j$ if and only if $\tilde{Y} \in Q_j$.

Now, for $j \in \mathbb{Z}^d$ with $p_j > 0$, generate $Z_j \sim \hat{\nu}(\cdot \cap Q_j)/p_j$ independent from $(X,\tilde{Y})$, and set
\[
Y = Z_j \quad \text{if \ $J(\tilde{Y}) = j$}.
\]
For any Borel set $A \subset \R^d$,
\[
\Prob(Y \in A) = \sum_{j: p_j > 0} p_j \frac{\hat{\nu}(A \cap Q_j)}{p_j} = \hat{\nu}(A),
\]
so that $(X,Y)$ provides a coupling for $(\hat{\mu},\hat{\nu})$. Denote by $\zeta$ the joint distribution of $(X,Y)$.

Since each $Z_j$ is supported in $Q_j$, both $\tilde{Y}$ and $Y$ are in the same cube, so that $\|\tilde{Y}-Y\| \le \sqrt{d}h$. As such,
\begin{equation}
\int \|T(x)-y\|^2 \, d\zeta (x,y) = \E[\|T(X)-Y\|^2] \le 2\underbrace{\E[\|T(X)-\tilde{Y}\|^2]}_{=\sfW_2^2(\hat{\gamma},\hat{\nu})} + 2dh^2. 
\label{eq: cost bound}
\end{equation}

We shall find an upper bound on $\sfKL(\zeta \| \hat{\mu} \otimes \hat{\nu})$. 
For any probability vector $(v_j)_{j \in \mathbb{Z}^d}$, let $\sfH(v) = -\sum_{j \in \mathbb{Z}^d} v_j \log v_j \ge 0$ denote the discrete entropy. Let $r_j (x) = \Prob(\tilde{Y} \in Q_j \mid X=x)$. For any Borel sets $A, B \subset \R^d$,
\[
\Prob (Y \in A, X \in B) = \int_B \left( \sum_{j: p_j > 0} r_j(x)\frac{\hat{\nu}(A \cap Q_j)}{p_j} \right) \, d\hat{\mu}(x), 
\]
which means that the conditional distribution of $Y$ given $X$ agrees with 
\[
\zeta_x(\cdot) = \sum_{j: p_j > 0} r_j(x)\frac{\hat{\nu}(\cdot \cap Q_j)}{p_j}. 
\]
Its density relative to $\hat{\nu}$ is 
\[
\sum_{j : p_j > 0} \frac{r_j(x)}{p_j} \mathbbm{1}_{Q_j}. 
\]
Hence, the chain rule for KL divergence (cf. Theorem 2.15 in \cite{polyanskiy2025information}) yields
\begin{equation}
\sfKL(\zeta \| \hat{\mu} \otimes \hat{\nu}) = \int \sfKL(\zeta_x \| \hat{\nu}) \, d\hat{\mu}(x) =\int \sum_{j: p_j > 0} r_j(x) \log \frac{r_j(x)}{p_j} \, d\hat{\mu}(x).
\label{eq: entropy bound}
\end{equation}
Here, we use the fact that $\int r_j(x) \, d\hat{\mu}(x) = p_j$ to obtain
\begin{equation}
\int \sum_{j: p_j > 0} r_j(x) \log \frac{r_j(x)}{p_j} \, d\hat{\mu}(x) = \sfH(p) - \int \sfH(r(x)) \, d\hat{\mu}(x) \le \sfH(p).
\label{eq: entropy bound supp}
\end{equation}
Combining (\ref{eq: basic inequality})--(\ref{eq: entropy bound supp}), we obtain
\begin{equation}
\frac{\alpha}{2\beta^2} \int \|T(x)-y\|^2 \, d\hat{\pi}_\varepsilon(x,y) + \varepsilon \sfKL(\hat{\pi}_\varepsilon \| \hat{\mu} \otimes \hat{\nu}) \le \frac{\beta}{\alpha^2} \big (\sfW_2^2(\hat{\gamma},\hat{\nu}) + dh^2\big) + \varepsilon \sfH(p).
\label{eq: step 2 bound}
\end{equation}

\medskip

\underline{Step 3}. We shall find an upper bound on $\sfH(p)$. Let $s_j(x) = \hat{\kappa}_x^\varepsilon(Q_j)$. Observe that, by construction, $\int s_j(x) \, d\hat{\mu}(x) = \hat{\nu}(Q_j) = p_j$. Let $\rho_x = d\hat{\kappa}_x^\varepsilon/d\hat{\nu}$. For $p_j > 0$, Jensen's inequality yields
\[
\int_{Q_j} \rho_x \log \rho_x \, d\hat{\nu} = p_j \int \rho_x \log \rho_x \frac{\mathbbm{1}_{Q_j}d\hat{\nu}}{p_j}  \ge p_j \frac{s_j(x)}{p_j}\log \frac{s_j(x)}{p_j} = s_j(x) \log \frac{s_j(x)}{p_j}.
\]
As such,
\[
\begin{split}
\sfKL(\hat{\kappa}_x^\varepsilon \| \hat{\nu}) &= \sum_{j: p_j > 0} \int_{Q_j}\rho_x \log \rho_x \, d\hat{\nu} \\
&\ge \sum_{j: p_j > 0} s_j(x) \log \frac{s_j(x)}{p_j} \\
&= - \sum_{j: p_j > 0}s_j(x)\log p_j - \sfH(s(x)).
\end{split}
\]
Integrating with respect to $\hat{\mu}$ and using the chain rule for KL divergence, we have
\[
\sfKL(\hat{\pi}_\varepsilon \| \hat{\mu} \otimes \hat{\nu}) = \int \sfKL(\hat{\kappa}_x^\varepsilon \| \hat{\nu}) \, d \hat{\mu}(x) \ge \sfH(p) - \int \sfH(s(x)) \, d\hat{\mu}(x),
\]
that is,
\[
\sfH(p) \le \sfKL(\hat{\pi}_\varepsilon \| \hat{\mu} \otimes \hat{\nu}) + \int \sfH(s(x)) \, d\hat{\mu}(x). 
\]
Plugging this bound into (\ref{eq: step 2 bound}) and canceling $\sfKL(\hat{\pi}_\varepsilon \| \hat{\mu} \otimes \hat{\nu})$, we obtain
\begin{equation}
\frac{\alpha}{2\beta^2} \int \|T(x)-y\|^2 \, d\hat{\pi}_\varepsilon(x,y) \le \frac{\beta}{\alpha^2} \big (\sfW_2^2(\hat{\gamma},\hat{\nu}) + dh^2\big) + \varepsilon \int \sfH(s(x)) \, d\hat{\mu}(x).
\label{eq: intermediate bound}
\end{equation}
It remains to find an upper bound on $\varepsilon \int \sfH(s(x)) \, d\hat{\mu}(x)$.

Let $t > 0$ be determined later, and let $j_x = J(T(x)) \in \mathbb{Z}^d$. Consider the probability vector $(v_{x,j})_{j \in \mathbb{Z}^d}$ given by
\[
v_{x,j}= \frac{e^{-t\|j-j_x\|^2}}{\mathsf{Z}_d(t)}, \ \mathsf{Z}_d(t) = \sum_{j \in \mathbb{Z}^d} e^{-t\|j\|^2}.
\]
Observe that
\[
0 \le \sfKL(s(x) \| (v_{x,j})_{j \in \mathbb{Z}^d})= \sum_{j \in \mathbb{Z}^d} s_j(x) \log \frac{s_j(x)}{v_{x,j}} = -\sfH(s(x)) +t\sum_{j \in \mathbb{Z}^d} s_j(x)\|j-j_x\|^2 + \log \mathsf{Z}_d(t).
\]
Rearranging terms, we have 
\[
\begin{split}
\sfH(s(x)) &\le t\sum_{j \in \mathbb{Z}^d} s_j(x)\|j-j_x\|^2 + \log \mathsf{Z}_d(t) \\
&= t\int \| J(y) - J(T(x)) \|^2 \, d\hat{\kappa}_x^\varepsilon(y) + \log \mathsf{Z}_d(t).
\end{split}
\]
Each coordinate of $J(y) - J(T(x))$ differs from the corresponding coordinate of $(y-T(x))/h$ by at most one, which implies that
\[
\| J(y) - J(T(x)) \|^2 \le 2h^{-2}\|y-T(x)\|^2 + 2d.
\]
Hence, using $d\hat{\kappa}_x^\varepsilon(y) d\hat{\mu}(x) = d\hat{\pi}_\varepsilon(x,y)$, we obtain
\begin{equation}
\varepsilon \int \sfH(s(x)) \, d\hat{\mu}(x) \le 2\varepsilon th^{-2}\int \|y-T(x)\|^2 \, d\hat{\pi}_\varepsilon(x,y) + \varepsilon \big ( 2td + \log \mathsf{Z}_d(t) \big). 
\label{eq: recursive bound}
\end{equation}
Now, choose
\[
h = \sqrt{\varepsilon} \quad \text{and} \quad t = \frac{\alpha}{8\beta^2},
\]
which guarantee
\[
 2\varepsilon th^{-2} = \frac{\alpha}{4\beta^2}.
\]
With this in mind, the conclusion of the proposition follows by combining (\ref{eq: intermediate bound}) and (\ref{eq: recursive bound}). 
\qed

\begin{remark}[On the gap function (\ref{eq: duality gap})]
\label{rem: gap function}
Extend $\varphi$ to $\R^d$ by $\varphi(x) = \infty$ on $\calX^c$, so that its convex conjugate is $\varphi^*(y) = \sup_{x \in \calX} (\langle x,y \rangle -\varphi(x))$. Observe that the lower inequality in (\ref{eq: smoothness}) implies that, for any $y\in\mathcal Y$, the function $x\mapsto\langle x,y\rangle-\varphi(x)$ attains its unique maximum over $\mathcal X$ at $x=S(y)$. Consequently, $\varphi^*(y)=\langle S(y),y\rangle-\varphi(S(y))$, so that
\[
B_\varphi(x,y)=\varphi(x)+\varphi^*(y)-\langle x,y\rangle.
\]
From convex analysis, $\alpha$-strong convexity of $\varphi$ implies that $\varphi^*$ is $1/\alpha$-smooth, and $\nabla \varphi^*(y) = S(y)$ for $y \in \calY$. As such, the gap function admits yet another expression
\begin{equation}
B_\varphi(x,y) = \varphi^*(y) - \varphi^*(T(x)) - \langle \underbrace{\nabla \varphi^*(T(x))}_{=x},y-T(x) \rangle.
\label{eq: gap different}
\end{equation}
The gap function of the form (\ref{eq: gap different})  is used in the stability analysis in \cite{manole2024plugin,balakrishnan2026stability}. In particular, the argument leading to (\ref{eq: basic inequality}) is adapted from those references. 
The main difficulty here lies in handling the entropy term in (\ref{eq: basic inequality}). Another use of the gap function appears in establishing convergence of entropic optimal transport as $\varepsilon \downarrow 0$; see \cite{pal2024on,carlier2023convergence,malamut2025convergence}.

\end{remark}

\subsection{Proof of Proposition~\ref{prop: two-sample stability}} 

We continue using the notation in the proof of the preceding proposition.
Recall that the conditional distribution $\hat{\kappa}_x^\varepsilon$ admits a canonical extension to $x \in \R^d$ (cf. Section \ref{sec: preliminaries}). We shall find an upper bound on 
\[
\iint \|y-T(x)\|^2 \, d\hat{\kappa}_x^\varepsilon(y) d\mu(x),
\]
which yields the desired result by Jensen's inequality. 
\medskip

\underline{Step 1} (Preliminaries).
For $s > 0$ and $x \in \calX$, set
\[
A_s(x) = \{y \in \calY: \|y-T(x)\| > s\} \quad \text{and} \quad
F_s(x) = \hat{\kappa}_x^\varepsilon(A_s(x)).
\]
Fix $r > 0$ and set $\eta = \alpha/(12\beta)$. For $x,z \in \calX$,
consider the half-space
\[
\begin{split}
H_{x,z} &= \left\{ y \in \R^d:
\langle z-x,y-T(z) \rangle >
\frac{\alpha r}{4}\|z-x\| \right\} \\
&= \left\{ y \in \R^d:
\langle z-x,y \rangle > \langle z-x,T(z) \rangle +
\frac{\alpha r}{4}\|z-x\| \right\}.
\end{split}
\]
Observe that
\[
\rho (y) := \frac{d\hat{\kappa}_z^\varepsilon}{d\hat{\kappa}_x^\varepsilon}(y)
= \frac{e^{\langle z-x,y \rangle/\varepsilon}}
{\int e^{\langle z-x,w \rangle/\varepsilon} \,
d\hat{\kappa}_x^\varepsilon(w)}.
\]
Since $H_{x,z}$ is an upper level set of the likelihood ratio, we obtain
\[
\hat{\kappa}_{z}^\varepsilon(H_{x,z}) \ge \hat{\kappa}_{x}^\varepsilon(H_{x,z}). 
\]
To see this, rewrite $H_{x,z}$ as $H_{x,z} = \{ \rho > b \}$ for some $b$ (that depends on $x,z$). Observe that:
\begin{itemize}
\item If $b\ge 1$, then $\rho\ge 1$ on $H_{x,z}$, so that
  \[
  \hat{\kappa}_z^\varepsilon(H_{x,z})
  =\int_{H_{x,z}}\rho\,d\hat{\kappa}_x^\varepsilon
  \ge \hat{\kappa}_x^\varepsilon(H_{x,z}).
  \]
\item If $b<1$, then $\rho\le 1$ on $H_{x,z}^c$, so that
  \[
  \hat{\kappa}_z^\varepsilon(H_{x,z}^c)
  =\int_{H_{x,z}^c}\rho\,d\hat{\kappa}_x^\varepsilon
  \le \hat{\kappa}_x^\varepsilon(H_{x,z}^c).
  \]
\end{itemize}
Further, for $y \in H_{x,z} \cap \calY$ (which forces $x \ne z$),
\[
\| y-T(z) \| \ge \left \langle \frac{z-x}{\|z-x\|}, y -T(z) \right \rangle > \frac{\alpha r}{4},
\]
which implies that $H_{x,z} \cap \calY \subset A_{\alpha r/4}(z)$. 
We conclude that
\begin{equation}
\hat{\kappa}_x^\varepsilon(H_{x,z}) \le \hat{\kappa}_z^\varepsilon(H_{x,z})
\le F_{\alpha r/4}(z).
\label{eq: conditional comparison}
\end{equation}

Now, fix $x \in \calX$ and $y \in A_{2\beta r}(x)$. Let $u = S(y)$,
so that $T(u) = y$. Since $T$ is $\beta$-Lipschitz,
\[
2\beta r < \|T(u)-T(x)\| \le \beta \|u-x\|.
\]
Hence, setting
\[
a = x + r \frac{u-x}{\|u-x\|},
\]
which belongs to $\calX$ by convexity of $\calX$, we have
$\|u-a\| = \|u-x\|-r > r$. We claim that
\begin{equation}
z \in B(a,2\eta r) \cap \calX
\ \Rightarrow \  y \in H_{x,z}.
\label{eq: half-space inclusion}
\end{equation}
Cf. Figure \ref{fig: half-space inclusion} below. 
\begin{figure}[htbp]
\centering
\definecolor{hsInk}{RGB}{35,50,67}
\definecolor{hsTeal}{RGB}{0,104,108}
\definecolor{hsRust}{RGB}{161,68,25}
\begin{tikzpicture}[font=\small, text=hsInk, draw=hsInk, line width=.65pt,
    >=stealth, line cap=round, line join=round,
    dot/.style={circle,fill=hsInk,inner sep=1.55pt},
    guide/.style={line width=.45pt,draw=hsInk!75}]
  \path[use as bounding box] (0,-.43) rectangle (14.5,4.38);
  \coordinate (x) at (.75,1.88);
  \coordinate (a) at (3.23,2.17);
  \coordinate (z) at (3.32,1.88);
  \coordinate (u) at (6.15,2.5115);

  \draw[draw=hsInk!60, fill=hsInk!4]
    (.18,1.80) .. controls (.18,3.10) and (1.99,4.20) .. (4.51,4.20)
    .. controls (6.03,4.20) and (6.84,3.60) .. (6.84,2.52)
    .. controls (6.84,1.19) and (4.99,.30) .. (2.68,.30)
    .. controls (1.21,.30) and (.18,.76) .. cycle;
  \node at (1.42,3.03) {$\calX$};
  \draw[hsTeal,dashed,fill=hsTeal!12] (a) circle (.416);
  \draw (x) -- (u);
  \draw[->,hsRust,thick,shorten >=2.3pt] (x) -- (z);
  \draw[guide] (3.23,2.59) -- (3.23,3.22)
    node[above,text=hsTeal] {$B(a,2\eta r)$};
  \node[dot,label=below left:$x$] at (x) {};
  \node[dot] at (a) {};
  \node at (3.23,2.38) {$a$};
  \node[dot,fill=hsRust] at (z) {};
  \node at (3.68,1.61) {$z$};
  \node[dot] at (u) {};
  \node at (5.55,2.05) {$u=S(y)$};
  \node at (1.96,2.30) {$r$};
  \node at (4.81,2.74) {$\|u-a\|>r$};
  \node[text=hsRust] at (2.02,1.58) {$z-x$};
  \node at (3.51,-.14) {\textup{(a)} Input space};

  \begin{scope}[xshift=7.49cm]
    \coordinate (t) at (1.00,1.91);
    \coordinate (y) at (6.14,3.06);
    \coordinate (p) at (6.14,1.91);
    \fill[hsTeal!10] (2.13,.30) rectangle (6.91,4.20);
    \draw[hsTeal,dashed,thick] (2.13,.30) -- (2.13,4.20);
    \node[text=hsTeal] at (3.35,3.56) {$H_{x,z}$};
    \draw[->,shorten >=2pt] (t) -- (y);
    \draw[guide,densely dashed] (y) -- (p);
    \draw[guide] (p) ++(-.15,0) -- ++(0,.15) -- ++(.15,0);
    \draw[->,hsRust,line width=.95pt] (t) -- (p);
    \draw[guide] (t) -- (1,.91);
    \draw[<->,thin] (1,1.04) -- (2.13,1.04)
      node[midway,below] {$\alpha r/4$};
    \node[dot] at (t) {};
    \node at (.57,2.23) {$T(z)$};
    \node[dot,fill=hsTeal,label=above:$y$] at (y) {};
    \node[text=hsRust] at (4.33,1.24)
       {$\displaystyle\frac{\langle z-x,y-T(z)\rangle}{\|z-x\|}$};
    \node at (3.51,-.14) {\textup{(b)} Output space};
  \end{scope}
\end{tikzpicture}
\caption{Half-space inclusion. For $y \in A_{2\beta r}(x)$, let
$a \in [x,S(y)]$ be such that $\|a-x\|=r$. If
$z \in B(a,2\eta r) \cap \calX$, then the scalar projection of
$y-T(z)$ onto the direction $z-x$ exceeds $\alpha r/4$,
so that $y \in H_{x,z}$.}
\label{fig: half-space inclusion}
\end{figure}
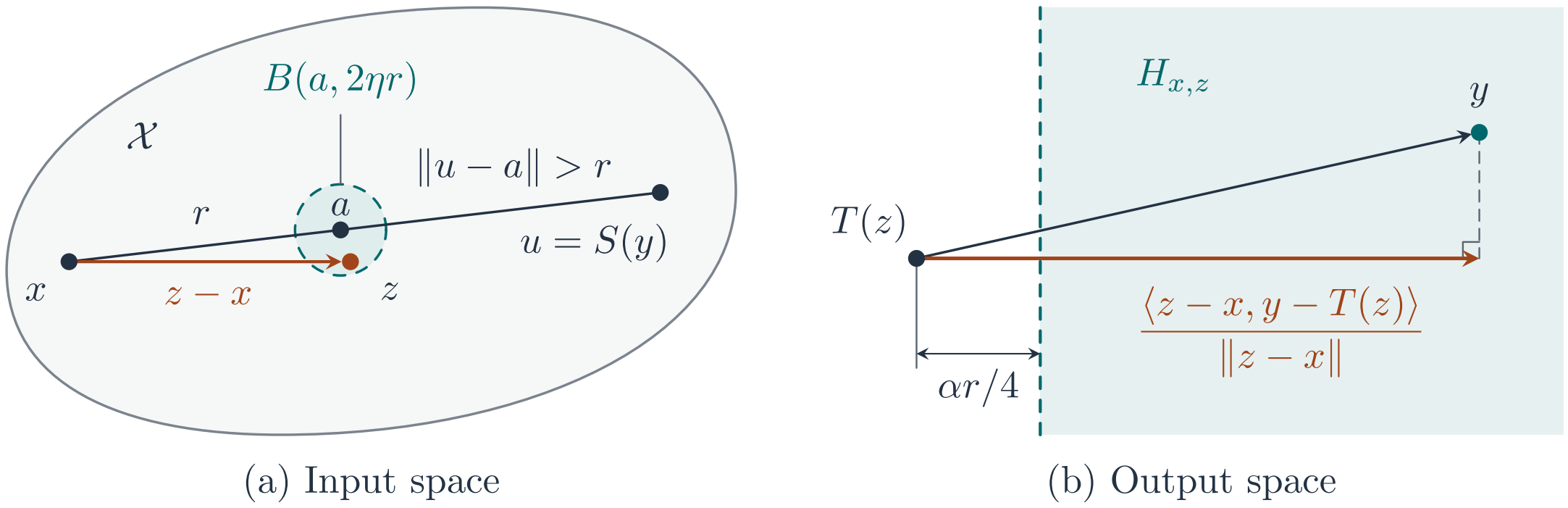

Indeed, since $a-x$ and $u-a$ are in the same direction, the lower
inequality in (\ref{eq: smoothness}) yields
\[
\begin{split}
\langle a-x,y-T(a) \rangle
&= \frac{r}{\|u-a\|}
\langle u-a,T(u)-T(a) \rangle \\
&\ge \alpha r \|u-a\|.
\end{split}
\]
For $z \in B(a,2\eta r) \cap \calX$, we have
$\|z-x\| \le r+2\eta r \le 2r$. Hence,
\[
\begin{split}
\langle z-x,y-T(z) \rangle
&= \langle a-x,y-T(a) \rangle
+ \langle z-a,y-T(a) \rangle + \langle z-x,T(a)-T(z) \rangle \\
&\ge \alpha r \|u-a\| - 2\eta\beta r \|u-a\|
- 4\eta\beta r^2 \\
&\ge (\alpha-6\eta\beta)r\|u-a\| \\
&= \frac{\alpha}{2}r\|u-a\| \\
&> \frac{\alpha r}{4}\|z-x\|,
\end{split}
\]
where we used the fact that $\|u-a\| > r$.
This proves (\ref{eq: half-space inclusion}).

\medskip

\underline{Step 2}.
Let $(X,Z)$ be an optimal coupling for $\sfW_2(\mu,\hat{\mu})$,
so that 
$\E[\|X-Z\|^2] = \sfW_2^2(\mu,\hat{\mu})$. Set
\[
K_r(x,w) = \frac{\mathbbm{1}_{\{\|x-w\| \le 2r\}}}
{\mu(B(w,2r))}, \quad x,w \in \calX.
\]
Observe that, by construction,
\begin{equation}
\int K_r(x,w) \, d\mu(x) = 1, \quad w \in \calX.
\label{eq: kernel normalization}
\end{equation}

Fix $x \in \calX$ and $y \in A_{2\beta r}(x)$, and take $a$ as
in Step 1. Whenever $X \in B(a,\eta r)$, we have $\|X-x\| < 2r$
and $B(X,2r) \subset B(a,4r)$. As such,
\begin{equation}
\E[K_r(x,X)\mathbbm{1}_{\{X \in B(a,\eta r)\}}] \ge \E \left [ \frac{\mathbbm{1}_{\{X \in B(a,\eta r)\}}}{\mu(B(X,2r))}\right]
\ge \frac{\mu(B(a,\eta r))}{\mu(B(a,4r))} \ge c,
\label{eq: ball probability}
\end{equation}
for some $c \gtrsim_{\alpha,\beta, D_0} 1$,  
where the last inequality follows from repeated applications of
the doubling condition (\ref{eq: doubling}). 

On the other hand, whenever $X \in B(a,\eta r)$ and
$\|X-Z\| \le \eta r$, we have $Z \in B(a,2\eta r)$, so that
$y \in H_{x,Z}$ by (\ref{eq: half-space inclusion}).
Combining this with (\ref{eq: ball probability}), we have
\[
c \le \E \left[ K_r(x,X) \left(
\mathbbm{1}_{\{y \in H_{x,Z}\}}
+ \mathbbm{1}_{\{\|X-Z\| > \eta r\}} \right) \right].
\]
Integrating both sides over $A_{2\beta r}(x)$ with respect to
$\hat{\kappa}_x^\varepsilon$ and using (\ref{eq: conditional comparison}),
we obtain
\[
\begin{split}
c F_{2\beta r}(x)
&\le \E \left[ K_r(x,X) \left(
\hat{\kappa}_x^\varepsilon(H_{x,Z})
+ \mathbbm{1}_{\{\|X-Z\| > \eta r\}} \right) \right] \\
&\le \E \left[ K_r(x,X) \left(
F_{\alpha r/4}(Z)
+ \mathbbm{1}_{\{\|X-Z\| > \eta r\}} \right) \right].
\end{split}
\]
Now, integrating with respect to $\mu$ and using
(\ref{eq: kernel normalization}), we obtain
\begin{equation}
c \int F_{2\beta r}(x) \, d\mu(x)
\le \int F_{\alpha r/4}(z) \, d\hat{\mu}(z)
+ \Prob(\|X-Z\| > \eta r).
\label{eq: tail comparison}
\end{equation}

\medskip

\underline{Step 3} (Conclusion).
Recall that, for any $b > 0$,
\[
\int_0^\infty 2r F_{br}(x) \, dr
= \frac{1}{b^2} \int \|y-T(x)\|^2 \, d\hat{\kappa}_x^\varepsilon(y).
\]
Hence, integrating both sides of (\ref{eq: tail comparison})
with respect to $2r \, dr$ over $(0,\infty)$, we obtain
\[
\begin{split}
&\frac{c}{4\beta^2}
\iint \|y-T(x)\|^2 \, d\hat{\kappa}_x^\varepsilon(y) d\mu(x) \\
&\le \frac{16}{\alpha^2}
\iint \|y-T(z)\|^2 \, d\hat{\kappa}_z^\varepsilon(y) d\hat{\mu}(z)
+ \frac{1}{\eta^2} \E[\|X-Z\|^2] \\
&= \frac{16}{\alpha^2}
\int \|y-T(x)\|^2 \, d\hat{\pi}_\varepsilon(x,y)
+ \frac{1}{\eta^2} \sfW_2^2(\hat{\mu},\mu).
\end{split}
\]
This yields the conclusion of the proposition.
\qed

\subsection{Proof of Proposition~\ref{prop: sinkhorn}}
We shall verify the following lemma concerning a comparison between $\sfW_2$ and $\TV$.
\begin{lemma}
\label{lem: W2-TV}
For Borel probability measures $\mu,\nu$ on $\R^d$ supported in a compact set $\calX$, we have $\sfW_2^2(\mu,\nu) \le \diam (\calX)^2 \TV(\mu,\nu)$. 
\end{lemma}
\begin{proof}[Proof of Lemma~\ref{lem: W2-TV}]
For completeness, we provide a proof. Pick any coupling $(X,Y)$ for $(\mu,\nu)$. Since $X,Y$ are supported in $\calX$, we have $\sfW_2^2(\mu,\nu) \le \E[\|X-Y\|^2] \le \diam (\calX)^2 \Prob (X \ne Y)$. Taking the infimum with respect to $(X,Y)$ gives the result. 
\end{proof}

We are ready to prove Proposition~\ref{prop: sinkhorn}. 

\begin{proof}[Proof of Proposition~\ref{prop: sinkhorn}]
We first observe the identity,
\begin{equation}
\hat{T}_{\varepsilon}^{[k]}
=T_\varepsilon^{\hat{\mu}_n^{[k]},\hat{\nu}_m}.
\label{eq: identity}
\end{equation}
Indeed, by construction, $\varphi^{[k]}(x)=\varepsilon\log\int
e^{(\langle x,y\rangle-\psi^{[k]}(y))/\varepsilon}
\,d\hat{\nu}_m(y)$. 
On the other hand,
\[
\int e^{(\langle x,y\rangle-\varphi^{[k]}(x))/\varepsilon}
\,d\hat{\mu}_n^{[k]}(x)
=
\int e^{(\langle x,y\rangle-\varphi^{[k-1]}(x))/\varepsilon}
\,d\hat{\mu}_n(x)
=e^{\psi^{[k]}(y)/\varepsilon},
\]
which shows that $(\varphi^{[k]},\psi^{[k]})$ solves the Schr\"{o}dinger system for $(\hat{\mu}_n^{[k]},\hat{\nu}_m)$, proving (\ref{eq: identity}). 

Now, applying Theorem~\ref{thm: stability} gives
\[
\|\hat{T}_{\varepsilon}^{[k]}-T\|_{L^2(\mu)}^2
\lesssim_{\xi}
\sfW_2^2(\hat{\mu}_n^{[k]},\mu)
+\sfW_2^2(\hat{\nu}_m,\nu)+\varepsilon.
\]
Since both $\hat{\mu}_n^{[k]}$ and $\hat{\mu}_n$ are supported in $\calX$, $\sfW_2^2(\hat{\mu}_n^{[k]},\hat{\mu}_n)
\le \diam(\calX)^2\TV(\hat{\mu}_n^{[k]},\hat{\mu}_n)$ by Lemma~\ref{lem: W2-TV}.
The triangle inequality yields (\ref{eq: early stopping}).

Set $\delta_k=\TV(\hat{\mu}_n^{[k]},\hat{\mu}_n)$ and let $F$ denote the dual objective in (\ref{eq: dual}) for $(\hat{\mu}_n,\hat{\nu}_m)$. The sequence $\delta_k$ is nonincreasing in $k$, $\delta_{k+1} \le \delta_k$. To see this,
observe that
\[
\begin{split}
2\delta_{k+1}
&=\int e^{-\varphi^{[k]}/\varepsilon}
\left|e^{\varphi^{[k+1]}/\varepsilon}
-e^{\varphi^{[k]}/\varepsilon}\right|d\hat{\mu}_n\\
&\le \int
\left|e^{-\psi^{[k+1]}(y)/\varepsilon}
-e^{-\psi^{[k]}(y)/\varepsilon}\right| \times
\underbrace{\int e^{(\langle x,y\rangle-\varphi^{[k]}(x))/\varepsilon}
d\hat{\mu}_n(x)}_{=e^{\psi^{[k+1]}(y)/\varepsilon}}
d\hat{\nu}_m(y)\\
&=\int\left|e^{(\psi^{[k+1]}-\psi^{[k]})/\varepsilon}-1\right|
d\hat{\nu}_m.
\end{split}
\]
Interchanging the roles of the two potentials yields
\[
\begin{split}
\int\left|e^{(\psi^{[k+1]}-\psi^{[k]})/\varepsilon}-1\right|
d\hat{\nu}_m &= \int e^{-\psi^{[k]}/\varepsilon}
\left|e^{\psi^{[k+1]}/\varepsilon}-e^{\psi^{[k]}/\varepsilon}\right|
d\hat{\nu}_m\\
&\le \int
\left|e^{-\varphi^{[k]}(x)/\varepsilon}
-e^{-\varphi^{[k-1]}(x)/\varepsilon}\right|\\
&\qquad\times
\underbrace{\int e^{(\langle x,y\rangle-\psi^{[k]}(y))/\varepsilon}
d\hat{\nu}_m(y)}_{=e^{\varphi^{[k]}(x)/\varepsilon}}
d\hat{\mu}_n(x)\\
&=\int\left|e^{(\varphi^{[k]}-\varphi^{[k-1]})/\varepsilon}-1\right|
d\hat{\mu}_n
=2\delta_k,
\end{split}
\]
which yields $\delta_{k+1} \le \delta_k$. 
For $1\le\ell\le k$, Pinsker's inequality (cf. Theorem 7.10 in \cite{polyanskiy2025information}) and Lemma~2 in \cite{altschuler2017near} give
\[
2\varepsilon(k-\ell+1)\delta_k^2  \le 2\varepsilon \sum_{j=\ell}^k \delta_j^2 
\le \varepsilon\sum_{j=\ell}^k \sfKL(\hat{\mu}_n\|\hat{\mu}_n^{[j]})
\le F(\varphi^{[\ell-1]},\psi^{[\ell]})-F(\varphi^{[k]},\psi^{[k]}).
\]
By the definition of $F$,
\[
\begin{split}
&F(\varphi^{[\ell-1]},\psi^{[\ell]})
-F(\varphi^{[k]},\psi^{[k]}) =\int(\varphi^{[\ell-1]}-\varphi^{[k]}) \,d\hat{\mu}_n
+\int(\psi^{[\ell]}-\psi^{[k]}) \,d\hat{\nu}_m \\
&\qquad+\varepsilon\iint
e^{(\langle x,y\rangle-\varphi^{[\ell-1]}(x)-\psi^{[\ell]}(y))/\varepsilon}\left(
1-e^{(\varphi^{[\ell-1]}(x)-\varphi^{[k]}(x)
+\psi^{[\ell]}(y)-\psi^{[k]}(y))/\varepsilon}
\right) \, d\hat{\mu}_n(x)d\hat{\nu}_m(y).
\end{split}
\]
Since the measure
\[
e^{(\langle x,y\rangle-\varphi^{[\ell-1]}(x)-\psi^{[\ell]}(y))/\varepsilon}
\,d\hat{\mu}_n(x)d\hat{\nu}_m(y)
\]
has marginals $\hat{\mu}_n^{[\ell]}$ and $\hat{\nu}_m$, the last term is bounded above by
\[
-\int(\varphi^{[\ell-1]}-\varphi^{[k]})\,d\hat{\mu}_n^{[\ell]}
-\int(\psi^{[\ell]}-\psi^{[k]})\,d\hat{\nu}_m,
\]
where we used the elementary inequality $1-e^{t} \le -t$.
Canceling the $\psi$-terms yields
\[
F(\varphi^{[\ell-1]},\psi^{[\ell]})
-F(\varphi^{[k]},\psi^{[k]}) \le \int(\underbrace{\varphi^{[\ell-1]}-\varphi^{[k]}}_{=:f^{[\ell]}})
\,d(\hat{\mu}_n-\hat{\mu}_n^{[\ell]}).
\]
Observe that $\nabla\varphi^{[j]}(x)\in \mathrm{conv}(\calY)$ for $j \ge 1$, where $\mathrm{conv}(\calY)$ denotes the convex hull of $\calY$.
Pick and fix any $\bar{x} \in \calX$. For $\ell \ge 2$, 
\[
|f^{[\ell]}(x) - f^{[\ell]}(\bar{x})| \le 2\diam (\calX) \diam (\calY), \ x \in \calX,
\]
so that 
\[
\begin{split}
\int f^{[\ell]} \, d(\hat{\mu}_n-\hat{\mu}_n^{[\ell]}) &= \int (f^{[\ell]}-f^{[\ell]}(\bar{x})) \, d(\hat{\mu}_n-\hat{\mu}_n^{[\ell]}) \\
&\le 2\diam (\calX) \diam (\calY) \sup_{|f| \le 1} \left | \int f \, d(\hat{\mu}_n-\hat{\mu}_n^{[\ell]}) \right | \\
&=4\diam (\calX) \diam (\calY) \delta_\ell.
\end{split}
\]
We conclude
\[
2\varepsilon (k-\ell+1) \delta_k^2 \le 4\diam(\calX) \diam(\calY) \delta_\ell, \ \ell \ge 2.
\]

For $k\ge2$, taking $\ell=1+\lfloor k/2\rfloor$ gives
\[
\varepsilon(k\delta_k)^2\le 8\diam(\calX)\diam(\calY)\ell\delta_\ell.
\]
Induction starting at $k=\ell=2$ yields
\[
\delta_k\le\frac{8\diam(\calX)\diam(\calY)}{\varepsilon k},\quad k\ge2,
\qquad
K_\tau\le 2+\frac{8\diam(\calX)\diam(\calY)}{\varepsilon\tau}.
\]
This completes the proof. 
\end{proof}

\subsection{Additional proofs}
\label{sec: auxiliary}
\subsubsection{Proof of Lemma~\ref{lem: spherical uniform}}

Let $\mu$ be the spherical uniform distribution, and let $\mathrm{Vol}$ denote the volume (Lebesgue measure). Let $0 < r \le 2$ and $x \in B(0,1)$ (if $r > 2$, then $\mu(B(x,r))=\mu(B(x,2r))=1$, so the conclusion is trivial). 
Since $B\left((1-r/2)x,r/2\right)
\subset B(x,r)\cap B(0,1)$, 
we have
\[
\mu(B(x,r))
\gtrsim_d
\frac{\mathrm{Vol}(B(x,r)\cap B(0,1))}
{(\|x\|+r)^{d-1}}
\gtrsim_d\frac{r^d}{(\|x\|+r)^{d-1}}.
\]
For the upper bound, we consider the two cases.
\begin{itemize}
\item If $\|x\|\ge2r$, then $\|y\|\ge\|x\|/2$ for $y\in B(x,r)$. Hence,
  \[
  \mu(B(x,r))
  \lesssim_d \frac{r^d}{\|x\|^{d-1}}
  \lesssim_d\frac{r^d}{(\|x\|+r)^{d-1}}.
  \]
\item If $\|x\|<2r$, then $B(x,r)\subset B(0,3r)$. Since the radius follows $\mathsf{Unif} [0,1]$,
  \[
  \mu(B(x,r))
  \le \mu(B(0,3r))
  \le 3r
  \lesssim_d\frac{r^d}{(\|x\|+r)^{d-1}}.
  \]
\end{itemize}
As such, for $0<r\le1$,
\[
\frac{\mu(B(x,2r))}{\mu(B(x,r))}
\lesssim_d
2^d\left(\frac{\|x\|+r}{\|x\|+2r}\right)^{d-1}
\lesssim_d 1.
\]
For $1 < r \le 2$, $\mu (B(x,2r)) =1$, while $\mu(B(x,r)) \ge \mu(B(x,1)) \gtrsim_{d} 1$, so that their ratio is $\lesssim_{d} 1$. \qed

\subsubsection{Proof of Lemma~\ref{lem: lipschitz}}
Define $D(x,z)=\varphi(x)-\varphi(z)-\langle T(z),x-z\rangle$. 
By assumption,
\[
0\le D(x,z)\le \frac{\beta}{2}\|x-z\|^2.
\]

Let $x,z\in\calX$ with $T(x)\neq T(z)$, and set
\[
u=\frac{T(x)-T(z)}{\|T(x)-T(z)\|}.
\]
For any $s>0$ such that $x-su \in \calX$, we have
\[
\begin{split}
0&\le D(x-su,z)\\
&=D(x-su,x)+D(x,z)
-s\langle T(x)-T(z),u\rangle\\
&\le \frac{\beta}{2}s^2
+\frac{\beta}{2}\|x-z\|^2
-s\|T(x)-T(z)\|.
\end{split}
\]
As such, 
\begin{equation}
\|T(x)-T(z)\|
\le \frac{\beta}{2s}\big( s^2+\|x-z\|^2 \big).
\label{eq: local estimate}
\end{equation}
Choosing $s=\|x-z\|$ gives
\begin{equation}
\|T(x)-T(z)\|\le \beta\|x-z\|,
\label{eq: local lipschitz}
\end{equation}
whenever $B(x,\|x-z\|) \subset \calX$.

Let $x,z\in \inte(\calX)$. By convexity and compactness of the segment $[x,z] = \{ sx + (1-s)z : s \in [0,1]\}$, there exists $r>0$ such that $B(y,r) \subset \calX$ for all $y \in [x,z]$. 
Choose $n$ large enough so that $\frac{\|x-z\|}{n}<r$ and consider
\[
x^{(i)}=x+\frac{i}{n}(z-x), \ i =0,1,\dots,n.
\]
Applying (\ref{eq: local lipschitz}), we obtain
\[
\|T(x)-T(z)\|
\le \sum_{i=1}^{n}\|T(x^{(i)})-T(x^{(i-1)})\|
\le \beta\sum_{i=1}^{n}\|x^{(i)}-x^{(i-1)}\|
=\beta\|x-z\|.
\]
We have shown that $T$ is $\beta$-Lipschitz on $\inte(\calX)$.

The final step is to extend the Lipschitz property from $\inte(\calX)$ to $\calX$. 
Since $\inte(\calX) \ne \varnothing$, one can find $a \in \inte(\calX)$ and $r'>0$ such that $B(a,r') \subset \calX$. 
For any $x\in\calX$, define
\[
x(t)=(1-t)x+ta,\quad 0<t<1.
\]
By convexity, $B(x(t),tr')
=(1-t)x+t B(a,r') \subset \calX$. 
Now, applying (\ref{eq: local estimate}) with $(x,z) = (x(t),x)$ and $s=tr'$, we obtain
\[
\|T(x(t))-T(x)\|
\le \frac{\beta t}{2r'}
\big ( (r')^2+\|a-x\|^2 \big).
\]
In particular, $T(x(t))\to T(x)$ as $t \downarrow 0$, even when $x \in \partial \calX$.

For any $x,z \in \calX$, one can choose sequences $x(t), z(t) \in \inte (\calX)$ such that $x(t) \to x, z(t) \to z, T(x(t)) \to T(x)$, and $T(z(t)) \to T(z)$ as $t \downarrow 0$. The conclusion of the lemma follows by noting that $\|T(x(t)) - T(z(t))\| \le \beta \|x(t)-z(t)\|$ and taking the limit as $t \downarrow 0$. 
\qed

\appendix

\section{Stability of the one-NN estimator}
\label{sec: one-NN}

We shall establish a stability bound for the one-NN estimator of
\cite{manole2024plugin}. Under Assumption \ref{asmp: standing}, this
bound enables us to remove the logarithmic factor in Corollary~5 of
\cite{balakrishnan2026stability} when $d>4$.

Let $X_1,\ldots,X_n \in \calX$ and $Y_1,\ldots,Y_m \in \calY$ be given,
and set
\[
\hat{\mu} = \frac{1}{n}\sum_{i=1}^n \delta_{X_i}, \quad
\hat{\nu} = \frac{1}{m}\sum_{j=1}^m \delta_{Y_j}.
\]
We assume here that $X_1,\dots,X_n, Y_1,\dots, Y_m$ are non-stochastic. 
Let $(\hat{\pi}_{ij})_{1 \le i \le n; 1 \le j \le m}$ be any nonnegative matrix solution to
\[
\inf_{(\pi_{ij})} \sum_{i=1}^n \sum_{j=1}^m
\frac{1}{2}\|X_i-Y_j\|^2 \pi_{ij}
\]
subject to the constraints
\[
\sum_{j=1}^m \pi_{ij} = \frac{1}{n}, \quad
\sum_{i=1}^n \pi_{ij} = \frac{1}{m}.
\]
Observe that $\hat{\pi}=\sum_{i,j} \hat{\pi}_{ij} \delta_{(X_i,Y_j)}$ is optimal for (\ref{eq: inner product}) with $(\mu,\nu) = (\hat{\mu},\hat{\nu})$. 
For $x \in \calX$, let 
\[
I(x) \in \argmin_{1 \le i \le n}\|x-X_i\|.
\]
The one-NN
estimator of \cite{manole2024plugin} is given by
\[
\hat{T}_{\mathrm{NN}}(x) = n\sum_{j=1}^m \hat{\pi}_{I(x),j}Y_j.
\]
The following theorem establishes a deterministic stability bound for $\hat{T}_{\mathrm{NN}}$.
\begin{theorem}[Stability for the one-NN estimator]
\label{thm: one-NN stability}
Under Assumption \ref{asmp: standing}, we have
\begin{equation}
\|\hat{T}_{\mathrm{NN}}-T\|_{L^2(\mu)}^2
\lesssim_{\alpha,\beta,D_0}
\sfW_2^2(\hat{\mu},\mu) + \sfW_2^2(\hat{\nu},\nu).
\label{eq: one-NN stability}
\end{equation}
\end{theorem}

\begin{proof}
By the gluing lemma, we may take $(X,Z,Y)$
such that $(X,Z)$ gives an optimal coupling for $(\mu,\hat{\mu})$
and $(Z,Y) \sim \hat{\pi}$. Recall that $\hat{\pi}$ is an optimal coupling for $(\hat{\mu},\hat{\nu})$. Marginally,
\[
X \sim \mu, \ Z \sim \hat{\mu}, \ Y \sim \hat{\nu}.
\]
We use the notation in the proofs of Propositions \ref{prop: one-sample stability} and \ref{prop: two-sample stability}. 

\medskip

\underline{Step 1} (Preliminaries).
Let $(V,W)$ be an optimal coupling for $(\hat{\gamma},\hat{\nu})$ with $\hat{\gamma} = T_{\#}\hat{\mu}$. Here, $(S(V),W) = (T^{-1}(V),W)$ is a coupling for $(\hat{\mu},
\hat{\nu})$ by (\ref{eq: inverse}). Observe that $\hat{\pi}$ is optimal for $(\hat{\mu},\hat{\nu})$ for the ground cost $B_{\varphi}$, 
\[
\hat{\pi} \in \argmin_{\pi \in \Pi(\hat{\mu},\hat{\nu})} \int B_\varphi \, d\pi. 
\]
Hence, using (\ref{eq: bregman}), we obtain
\begin{equation}
\begin{split}
\frac{\alpha}{2\beta^2}\E[\|Y-T(Z)\|^2]&\le \E[B_\varphi(Z,Y)]
\le \E[B_\varphi(S(V),W)] \\
&\le \frac{\beta}{2\alpha^2} \E[\|V-W\|^2]
= \frac{\beta}{2\alpha^2}\sfW_2^2(\hat{\gamma},\hat{\nu}).
\end{split}
\label{eq: one-NN plan}
\end{equation}

\medskip

\underline{Step 2}.
Fix $r>0$ and set $\eta=\alpha/(12\beta)$. Suppose that
\[
\| \hat{T}_{\mathrm{NN}}(x) - T(x) \| >3\beta r \quad \text{and} \quad \| x - X_{I(x)} \| \le \eta r
\]
for some $x\in\calX$.
Since $T$ is $\beta$-Lipschitz, 
\[
\|\hat{T}_{\mathrm{NN}}(x)-T(X_{I(x)})\|\ge \| \hat{T}_{\mathrm{NN}}(x) - T(x) \| -\beta \| x - X_{I(x)} \|>2\beta r.
\]
Since $\hat{T}_{\mathrm{NN}}(x)$ is a convex combination of the $Y_j$'s, one can choose
$y=Y_j$ with $\hat{\pi}_{I(x),j}>0$ such that $\|y-T(X_{I(x)})\|>2\beta r$.
In addition, since $\|S(y)-X_{I(x)}\|\ge\|y-T(X_{I(x)})\|/\beta>2r$, one may take
$a\in[X_{I(x)},S(y)]$ with $\|a-X_{I(x)}\|=r$.

Observe that $\spt(\hat{\pi})$ is cyclically monotone by optimality (cf. Remark 5.11 in \cite{villani2009optimal}), so that
 any $(z,w)\in\spt(\hat{\pi})$ satisfies
\[
\langle z-X_{I(x)},w-y\rangle\ge 0.
\]
As such, if $z\in B(a,2\eta r)$, then the half-space inclusion
(\ref{eq: half-space inclusion}) yields
\[
\langle z-X_{I(x)},w-T(z)\rangle
\ge \langle z-X_{I(x)},y-T(z)\rangle
> \frac{\alpha r}{4}\|z-X_{I(x)}\|,
\]
which implies 
\[
\|w-T(z)\|>\frac{\alpha r}{4}.
\]
It follows that
\begin{equation}
\{ X\in B(a,\eta r) \} \cap \{ \|X-Z\| \le \eta r \} \subset 
\{  Z \in B(a,2\eta r) \} \subset \{ \|Y-T(Z) \| >\alpha r/4 \}.
\label{eq: one-NN ball}
\end{equation}

\medskip

\underline{Step 3} (Conclusion).
Recall the kernel 
\[
K_r(x,w)=\frac{\ind_{\{\|x-w\|\le 2r\}}}{\mu(B(w,2r))}
\]
from the proof of Proposition~\ref{prop: two-sample stability}.
For $x$ and $a$ as in Step 2, whenever $X\in B(a,\eta r)$, 
\[
\|X-x\|\le \| X-a \| + \| a-X_{I(x)}\| + \|X_{I(x)} - x \| \le \eta r+r+\eta r<2r, \]
and
$B(X,2r)\subset B(a,4r)$.
Hence, by the doubling condition (\ref{eq: doubling}) and
the inclusion (\ref{eq: one-NN ball}),
\[
\begin{split}
c &\le \frac{\mu(B(a,\eta r))}{\mu(B(a,4r))}
\le \E[K_r(x,X)\ind_{\{X\in B(a,\eta r)\}}] \\
&\le \E\big[K_r(x,X)
  \big(\ind_{\{\|X-Z\|>\eta r\}}+\ind_{\{\|Y-T(Z)\|>\alpha r/4\}}\big)\big]
\end{split}
\]
for some $c \gtrsim_{\alpha,\beta,D_0} 1$.
Integrating over $\{x: \|\hat{T}_{\mathrm{NN}}(x)-T(x)\| >3\beta r, \|x-X_{I(x)}\| \le \eta r\}$ with
respect to $\mu$ and using (\ref{eq: kernel normalization}), we obtain
\[
\begin{split}
&c \Prob \big( \|\hat{T}_{\mathrm{NN}}(X)-T(X)\| >3\beta r, \|X-X_{I(X)}\|  \le \eta r\big) \\
&\quad \le \Prob (\|X-Z\| > \eta r) + \Prob(\|Y-T(Z)\|>\alpha r/4).
\end{split}
\]
Rearranging terms and using $\|X-X_{I(X)}\| \le \|X-Z\|$, we obtain
\[
\begin{split}
&\Prob(\|\hat{T}_{\mathrm{NN}}(X)-T(X)\|>3\beta r) \\
&\le \Prob(\|X-X_{I(X)}\|>\eta r) 
+c^{-1}\big(\Prob(\|X-Z\|>\eta r)+\Prob(\|Y-T(Z)\|>\alpha r/4)\big) \\
&\le (1+c^{-1})\Prob(\|X-Z\|>\eta r)+c^{-1}\Prob(\|Y-T(Z)\|>\alpha r/4).
\end{split}
\]
Integrating with respect to $2r\,dr$ over $(0,\infty)$ and applying
(\ref{eq: one-NN plan}), we obtain
\[
\E[\|\hat{T}_{\mathrm{NN}}(X)-T(X)\|^2]\lesssim_{\alpha,\beta,D_0}
\E[\|X-Z\|^2]+\E[\|Y-T(Z)\|^2]
\lesssim_{\alpha,\beta}
\sfW_2^2(\mu,\hat{\mu})+\sfW_2^2(\hat{\gamma},\hat{\nu}).
\]
The final claim follows by 
$\sfW_2(\hat{\gamma},\hat{\nu})\le
\beta\sfW_2(\hat{\mu},\mu)+\sfW_2(\nu,\hat{\nu})$. 
\end{proof}

\section{Faster rates under strongly log-concave marginals}
\label{sec: log-concave}

For given $0 < \ell \le L$, let $\calF_{\ell, L}$ be the class of distributions on $\R^d$ with positive densities $p$ on $\R^d$ with $\log p \in C^2(\R^d)$ satisfying
\begin{equation}
\ell I_d \preceq -\nabla^2 \log p(x) \preceq L I_d,
\quad x \in \R^d.
\label{eq: log-density bounds}
\end{equation}
Instead of Assumption \ref{asmp: standing}, suppose that $d>4$ and
that $\mu,\nu \in \calF_{\ell,L}$. 
Let $X_1,\ldots,X_n \stackrel{\text{i.i.d.}}{\sim} \mu$ and $Y_1,\ldots,Y_m \stackrel{\text{i.i.d.}}{\sim} \nu$ be independent samples. We estimate the
Brenier map $T=T^{\mu,\nu}$ by smoothing the empirical distributions
with a higher-order kernel, which gives improved rates, from $(n \wedge m)^{-2/d}$ to $(n \wedge m)^{-6/(d+4)}$. 

By Caffarelli's contraction theorem \cite{caffarelli2000monotonicity}
applied in both directions (see also Theorem~1 in \cite{chewi2023an}),
$T$ and its inverse are $\beta$- and $1/\alpha$-Lipschitz, respectively,
where
\begin{equation}
\alpha=\sqrt{\ell/L},\quad \beta=\sqrt{L/\ell}.
\label{eq: lipschitz log concave}
\end{equation}
Hence, the Brenier potential satisfies (\ref{eq: smoothness}) on $\R^d$.
Corollary~6 in \cite{balakrishnan2026stability} establishes $O((n \wedge m)^{-2/d}\log n)$ rates for the one-NN estimator, which turn out to be suboptimal by a polynomial factor, as shown in the next theorem.\footnote{See also Section 4 in \cite{wang2026computational} for
a related result under additional assumptions.} 

\begin{theorem}[Faster rates under strong log-concavity]
\label{thm: log-concave}
There exists an estimator $\breve{T}_{n,m}$ based on $X_1,\dots,X_n,Y_1,\dots,Y_m$ such that 
\[
\E\big[\|\breve{T}_{n,m}-T\|_{L^2(\mu)}^2\big]
\lesssim_{d,\ell,L}
n^{-6/(d+4)}+m^{-6/(d+4)}.
\]
\end{theorem}

The construction of the estimator builds on the following proposition, whose proof is deferred after the proof of Theorem~\ref{thm: log-concave}.

\begin{proposition}
\label{prop: log-concave}
There exists an estimator $\breve{\mu}_n$ for $\mu$ based on
$X_1,\ldots,X_n$ such that
\begin{equation}
\E[\sfW_2^2(\breve{\mu}_n,\mu)]
\lesssim_{d,\ell,L} n^{-6/(d+4)}.
\label{eq: smoothed input rate}
\end{equation}
The measure $\breve{\mu}_n$ is absolutely continuous. 
\end{proposition}

Applying the same construction to $Y_1,\ldots,Y_m$ gives an estimator
$\breve{\nu}_m$ satisfying
\[
\E[\sfW_2^2(\breve{\nu}_m,\nu)]
\lesssim_{d,\ell,L} m^{-6/(d+4)}.
\]

\begin{proof}[Proof of Theorem~\ref{thm: log-concave}]

Let $\bar{\mu}_n \in \calF_{\ell,L}$ be an approximate $\sfW_2$-projection of $\breve{\mu}_n$ onto $\calF_{\ell,L}$ such that 
\[
\sfW_2(\bar{\mu}_n,\breve{\mu}_n) \le \inf_{\mu' \in \calF_{\ell,L}} \sfW_2(\mu',\breve{\mu}_n) + n^{-1}. 
\]
Likewise, let $\bar{\nu}_m \in \calF_{\ell,L}$ be an approximate $\sfW_2$-projection of $\breve{\nu}_m$ onto $\calF_{\ell,L}$ such that 
\[
\sfW_2(\bar{\nu}_m,\breve{\nu}_m) \le \inf_{\nu' \in \calF_{\ell,L}} \sfW_2(\nu',\breve{\nu}_m) + m^{-1}. 
\]
The Brenier potential for $(\bar{\mu}_n,\bar{\nu}_m)$ satisfies (\ref{eq: smoothness}) on $\R^d$ with (\ref{eq: lipschitz log concave}).
Now, applying Theorem~3 in \cite{balakrishnan2026stability} with $(P,Q) = (\bar{\mu}_n,\bar{\nu}_m)$ and $(\hat{P},\hat{Q}) = (\mu,\nu)$ and using Jensen's inequality, we have
\[
\|T^{\bar{\mu}_n,\bar{\nu}_m} - T\|_{L^2(\mu)}^2 \lesssim_{\ell,L} \sfW_2^2(\mu,\bar{\mu}_n) + \sfW_2^2(\nu,\bar{\nu}_m) \lesssim \sfW_2^2(\mu,\breve{\mu}_n) + \sfW_2^2(\nu,\breve{\nu}_m) + n^{-2} + m^{-2}. 
\]
Taking expectation gives the desired result with $\breve{T}_{n,m} = T^{\bar{\mu}_n,\bar{\nu}_m}$.  
\end{proof}

\begin{remark}[Case with known $\mu$]
If $\mu$ is known, then Corollary~1 in \cite{balakrishnan2026stability} implies
\[
\|T^{\mu,\breve{\nu}_m} - T^{\mu,\nu}\|_{L^2(\mu)}^2 \le \frac{\beta}{\alpha}\sfW_2^2(\breve{\nu}_m,\nu). 
\]
Taking expectation, we obtain $\E[\|T^{\mu,\breve{\nu}_m} - T^{\mu,\nu}\|_{L^2(\mu)}^2] \lesssim_{d,\ell,L} m^{-6/(d+4)}$. 
\end{remark}

We will prove Proposition~\ref{prop: log-concave}. The proof builds on a comparison of $\sfW_2$ with the dual Sobolev norm; see \cite{peyre2018comparison}. Similar techniques were used by \cite{niles2022minimax,manole2024plugin}.

\begin{proof}[Proof of Proposition~\ref{prop: log-concave}]
Set $\tau=6/(d+4)<1$. Throughout the proof, $c,C$ denote positive
constants that depend only on $d,\ell,L$ and may change from line to line. Let $p$ denote the density of $\mu$. 
Partition $\R^d$ into half-open cubes $Q_j=j+[0,1)^d$, $j\in\mathbb{Z}^d$.
Set
\[
w_j=\mu(Q_j), \quad N_j=n\hat{\mu}_n(Q_j), \quad
\mu^{(j)}=\frac{\mu(\cdot\cap Q_j)}{w_j}.
\]
Let $p_j=p/w_j$ on $\overline{Q}_j$ denote the density of $\mu^{(j)}$.
We shall estimate $w_j$ by $N_j/n$ and, for $N_j>0$, estimate $p_j$
using the observations in $Q_j$.

Let $x_0$ be the maximizer of $p$ and set $r_j=\dist(x_0,Q_j)$.
We first observe that
\begin{equation}
w_j\le Ce^{-cr_j^2} \quad \text{and}
 \quad\sup_{x\in Q_j}\left(p_j(x)+\frac{1}{p_j(x)}
+\|\nabla^2 p_j(x)\|_{\op}\right)\le Ce^{Cr_j},
\label{eq: conditional density bounds}
\end{equation}
where $\| \cdot \|_{\op}$ denotes the operator norm for matrices. 
Indeed, expanding $\log p$ around $x_0$ and using
(\ref{eq: log-density bounds}), we have
\[
e^{-L\|x-x_0\|^2/2}\le\frac{p(x)}{p(x_0)}
\le e^{-\ell\|x-x_0\|^2/2}, \quad
\|\nabla\log p(x)\|\le L\|x-x_0\|.
\]
Integrating the lower bound on $p(x)/p(x_0)$ yields
$p(x_0)\le (L/(2\pi))^{d/2}$, which implies $w_j = \int_{Q_j} p \, dx \le Ce^{-cr_j^2}$.
Also, since $\|x-x_0\|\le r_j+\sqrt d$ for $x\in Q_j$, we have
\[
\frac{\sup_{Q_j}p}{\inf_{Q_j}p}
\le e^{L\sqrt d(r_j+\sqrt d)},\quad
\|\nabla^2p_j\|_{\op}\le p_j\big(L+\|\nabla\log p\|^2\big).
\]
Since $\inf_{Q_j}p\le w_j\le\sup_{Q_j}p$, we obtain
(\ref{eq: conditional density bounds}).

\medskip

\underline{Step 1} (Estimation of $p_j$).
Fix $j$ and condition on $N_j=t\ge 1$. The observations in $Q_j$,
denoted by $Z_1,\ldots,Z_t$, are i.i.d.\ with density
$p_j$. Precisely, let $X_{i_1},\dots,X_{i_t}$ be the observations contained in $Q_j$ with $i_1< \cdots < i_t$, and conditional on $N_j = t$, $(Z_1,\dots,Z_t) = (X_{i_1},\dots,X_{i_t})$ are i.i.d. with density $p_j$. Let $\E_t$ denote the corresponding conditional expectation.

For a cube $Q$, let $H^1(Q)$ be the Sobolev space defined by the completion of $C^1(\overline Q)$
with respect to the norm
\[
\|f\|_{H^1(Q)}^2=\int_Q(f^2+\|\nabla f\|^2)\,dx.
\]
For $v\in L^2(Q_j)$, consider the dual Sobolev norm
\[
\|v\|_{*,j}:=\|v\|_{H^1(Q_j)^*}
=\sup_{\substack{f\in C^1(\overline{Q}_j)\\ \|f\|_{H^1(Q_j)}\le 1}}
\left|\int_{Q_j}fv\,dx\right|.
\]
We shall construct a probability density estimator $\hat{p}_j$ on $Q_j$ such that
\begin{equation}
\E_t\big[\|\hat{p}_j-p_j\|_{*,j}^2\big]\le Ce^{Cr_j}t^{-\tau}.
\label{eq: conditional density error}
\end{equation}
For a similar bound using wavelets, see the proof of Proposition~E.1
of \cite{park2026minimax}.

Let $k$ be a bounded third-order kernel supported in $[0,1]$, satisfying $\int k(s) \, ds =1$ and $\int sk(s) \, ds = \int s^2 k(s) \, ds = 0$, and set
$h=\frac{1}{2}t^{-1/(d+4)}$. Following Section 2.2 of \cite{bertin2019adaptive},
we define, for $a\in\{0,1\}^d$,
\[
R_a=j+\frac{a+[0,1)^d}{2}, \quad
K_a(u)=\prod_{\ell=1}^d k\big((-1)^{a_\ell}u_\ell\big).
\]
Then $x+h\,\spt(K_a)\subset\overline{Q}_j$ for $x\in R_a$, and
\begin{equation}
\int K_a(u)\,du=1,\quad \int uK_a(u)\,du=0,\quad
\int uu^\top K_a(u)\,du=0.
\label{eq: kernel moments}
\end{equation}
Observe that $Q_j$ is partitioned into $\bigcup_{a \in \{0,1\}^d}R_a$. 
For $x\in R_a$, consider
\[
\hat{g}_t(x)=\frac1t\sum_{i=1}^t K_h(x,Z_i) \quad \text{with} \quad K_h(x,z)=h^{-d}K_a((z-x)/h). 
\]
Since $\hat{g}_t$ may take negative values, 
as in \cite{manole2024plugin}, we modify $\hat{g}_t$ as
\[
\hat{g}_t^+=\max \{ \hat{g}_t, 0 \},\quad A_t=\int_{Q_j}\hat{g}_t^+\,dx,\quad
\hat{p}_j=
\begin{cases}
\frac{\hat{g}_t^+}{A_t} & \text{if  $A_t\ge 1/2$},\\
1 & \text{otherwise}.
\end{cases}
\]

We first bound the bias for $\hat{g}_t$. For $x\in R_a$, we observe that
\[
\E_t[\hat{g}_t(x)]-p_j(x)
=\int K_a(u)\{p_j(x+hu)-p_j(x)\}\,du=\div F_a(x),
\]
where $\div$ denotes the divergence and 
\[
F_a(x)=\int K_a(u)u\int_0^h p_j(x+su)\,ds\,du.
\]
Recalling the kernel construction (see (\ref{eq: kernel moments})), we may subtract
$p_j(x)+s\langle\nabla p_j(x),u\rangle$ from $p_j(x+su)$ in the
definition of $F_a$. Hence, by Taylor's theorem and
the estimate in (\ref{eq: conditional density bounds}), we have
\[
|\E_t[\hat{g}_t(x)]-p_j(x)|\le Ce^{Cr_j}h^2,\quad
\|F_a(x)\|\le Ce^{Cr_j}\int_0^h s^2\,ds\le Ce^{Cr_j}h^3.
\]
For any test function $f\in C^1(\overline{Q}_j)$, the divergence theorem (cf. Theorem~4.6~(ii) in \cite{evans1992measure}) yields 
\[
\int_{R_a} f(\E_t[\hat{g}_t]-p_j)\,dx
=-\int_{R_a}\langle\nabla f,F_a\rangle\,dx
+\int_{\partial R_a} f\langle F_a, \mathfrak{n} \rangle\,d\sigma,
\]
where $\mathfrak{n}$ is the outward unit normal to $\partial R_a$ and $\sigma$ is the surface measure.
Using the trace inequality
$(\int_{\partial R_a}|f|^2 \, d\sigma)^{1/2} \le C\|f\|_{H^1(R_a)}$
(cf. Theorem~4.6~(i) in \cite{evans1992measure}), we obtain
\[
\left|\int_{R_a} f(\E_t[\hat{g}_t]-p_j)\,dx\right|
\le Ce^{Cr_j}h^3\|f\|_{H^1(R_a)}.
\]
Summing over $a\in\{0,1\}^d$ and taking the supremum over
$\|f\|_{H^1(Q_j)}\le1$, we obtain
$\|\E_t[\hat{g}_t]-p_j\|_{*,j}\le Ce^{Cr_j}h^3$.

Next, we bound the stochastic error for $\hat{g}_t$. Since $d>2$, we have the
Sobolev embedding $H^1(Q_j)\subset L^{2d/(d-2)}(Q_j)$
(cf. Theorem~7.26 in \cite{gilbarg2001elliptic} with $k=1$ and $p=2$).
Hence, by H\"older's inequality
and $|K_h(x,z)|\le Ch^{-d}\ind_{\{\|x-z\|_\infty\le h\}}$,
\[
\|K_h(\cdot,z)\|_{*,j}
\le C\|K_h(\cdot,z)\|_{L^{2d/(d+2)}(Q_j)}
\le Ch^{-d}(h^d)^{(d+2)/(2d)}=Ch^{1-d/2}.
\]
Here, $\| \cdot \|_\infty$ denotes the max norm on $\R^d$. Conditional on $N_j=t$, one may view $K_h(\cdot,Z_1),\dots,K_h(\cdot,Z_t)$ as independent random variables with values in the (separable) Hilbert space $H^1(Q_j)^*$ (the Hilbert space dual to $H^1(Q_j)$). 
As such, $\E_t[\| \hat{g}_t - \E_t[\hat{g}_t]\|_{*,j}^2] \le t^{-1}\E_t[\|K_h(\cdot,Z_1)\|_{*,j}^2]$.
Combining the bias bound, we obtain
\[
\begin{split}
\E_t\big[\|\hat{g}_t-p_j\|_{*,j}^2\big]
&\le \|\E_t[\hat{g}_t]-p_j\|_{*,j}^2+t^{-1}\E_t[\|K_h(\cdot,Z_1)\|_{*,j}^2]\\
&\le Ce^{Cr_j}(h^6+t^{-1}h^{2-d})\le Ce^{Cr_j}h^6.
\end{split}
\]

It remains to account for truncation and normalization. Using the bound $|K_h(x,z)|\le Ch^{-d}\ind_{\{\|x-z\|_\infty\le h\}}$ and the estimate in (\ref{eq: conditional density bounds}), we have
$\E_t[|K_h(x,Z_1)|^p]\le Ce^{Cr_j}h^{-d(p-1)}$ for $p=2,4$.
Expanding the fourth moment and using independence,
we obtain
\[
\begin{split}
\E_t\big[|\hat{g}_t(x)-\E_t[\hat{g}_t(x)]|^4\big]
&\lesssim \frac{\E_t[K_h(x,Z_1)^4]+t(\E_t[K_h(x,Z_1)^2])^2}{t^3}\\
&\le Ce^{Cr_j}\big((th^d)^{-3}+(th^d)^{-2}\big)\le Ce^{Cr_j}h^8.
\end{split}
\]
Together with the pointwise bias bound, we obtain
$\E_t[|\hat{g}_t(x)-p_j(x)|^4]\le Ce^{Cr_j}h^8$.
Since $0\le\hat{g}_t^+-\hat{g}_t\le|\hat{g}_t-p_j|^2/p_j$,
\[
\E_t\big[\|\hat{g}_t^+-\hat{g}_t\|_{*,j}^2\big]
\le\int_{Q_j}\frac{\E_t[|\hat{g}_t(x)-p_j(x)|^4]}{p_j(x)^2}\,dx
\le Ce^{Cr_j}h^8.
\]
Taking $f=1$ in the definition of the dual Sobolev norm  gives $|A_t-1|\le\|\hat{g}_t^+-p_j\|_{*,j}$. If $A_t\ge1/2$, then
\[
\hat{p}_j-p_j=A_t^{-1}\big\{\hat{g}_t^+-p_j+(1-A_t)p_j\big\},
\]
while if $A_t<1/2$, then $\hat{p}_j=1$ and $|A_t-1|>1/2$. In either case,
\[
\|\hat{p}_j-p_j\|_{*,j}
\le 2(1+\|p_j\|_{*,j})\|\hat{g}_t^+-p_j\|_{*,j}.
\]
Combining the preceding bounds and using
$\|p_j\|_{*,j}\le\|p_j\|_{L^2(Q_j)}\le Ce^{Cr_j}$ and
$h^6=2^{-6}t^{-\tau}$, we obtain (\ref{eq: conditional density error}).

\medskip

\underline{Step 2}.
For $N_j>0$, let $\hat{\mu}^{(j)}$ be the (random) probability measure defined by $d\hat{\mu}^{(j)} = \mathbbm{1}_{Q_j}\hat{p}_j \,dx$.
Define our estimator $\breve{\mu}_n$ and an intermediate measure
$\tilde{\mu}_n$ by
\[
\breve{\mu}_n=\sum_{j:N_j>0}\frac{N_j}{n}\hat{\mu}^{(j)},\quad
\tilde{\mu}_n=\sum_{j:N_j>0}\frac{N_j}{n}\mu^{(j)}.
\]
Taking a mixture of optimal couplings for $(\mu^{(j)},\hat{\mu}^{(j)})$
with weights $N_j/n$, we have
\[
\sfW_2^2(\breve{\mu}_n,\tilde{\mu}_n)
\le \sum_{j:N_j>0}\frac{N_j}{n}\sfW_2^2(\mu^{(j)},\hat{\mu}^{(j)}).
\]

For $f\in C^1(\R^d)$, let $\bar f_j=\int_{Q_j}f\,dx$. By the Poincar\'e
inequality on $Q_j$ (cf. equation (7.45) in \cite{gilbarg2001elliptic} with
$p=2$),
\[
\|f-\bar f_j\|_{H^1(Q_j)}^2
\le C\int_{Q_j}\|\nabla f\|^2\,dx
\le\frac{C}{\inf_{Q_j}p_j}\int_{\R^d}\|\nabla f\|^2\,d\mu^{(j)}.
\]
Now, applying Theorem~2.1 in \cite{peyre2018comparison} with $M=\R^d$
and reference measure $\mu^{(j)}$ (see also (2.3)--(2.4) therein), we have
\[
\begin{split}
\sfW_2(\mu^{(j)},\hat{\mu}^{(j)})
&\le 2\sup_{\substack{f\in C^1(\R^d)\\
\int_{\R^d}\|\nabla f\|^2\,d\mu^{(j)}\le1}}
\left|\int_{Q_j}(f-\bar f_j)(\hat{p}_j-p_j)\,dx\right|\\
&\le\frac{C}{\sqrt{\inf_{Q_j}p_j}}
\sup_{\substack{f\in C^1(\overline{Q}_j)\\ \|f\|_{H^1(Q_j)}\le1}}
\left|\int_{Q_j}f(\hat{p}_j-p_j)\,dx\right|\\
&=\frac{C}{\sqrt{\inf_{Q_j}p_j}}\|\hat{p}_j-p_j\|_{*,j},
\end{split}
\]
where the first inequality uses $\int_{Q_j}(\hat{p}_j-p_j)\,dx=0$,
and the second follows by restricting $f-\bar f_j$ to $\overline{Q}_j$
and using the preceding Poincar\'e inequality.

Combining this bound with (\ref{eq: conditional density bounds}) and
(\ref{eq: conditional density error}), we obtain
$\E_t[\sfW_2^2(\mu^{(j)},\hat{\mu}^{(j)})]\le Ce^{Cr_j}t^{-\tau}$.
Conditioning on $N_j$, we obtain
\[
\E[\sfW_2^2(\breve{\mu}_n,\tilde{\mu}_n)]
\le \frac{C}{n}\sum_{j \in \mathbb{Z}^d} e^{Cr_j}\E[N_j^{1-\tau}]
\le Cn^{-\tau}\sum_{j \in \mathbb{Z}^d} e^{Cr_j}w_j^{1-\tau},
\]
where we used $\E[N_j^{1-\tau}]\le (nw_j)^{1-\tau}$ by Jensen's inequality.
Since $\tau<1$ and $\|x-x_0\|^2\le 2r_j^2+2d$ for $x\in Q_j$,
we conclude from (\ref{eq: conditional density bounds}) that
\[
\sum_{j \in \mathbb{Z}^d} e^{Cr_j}w_j^{1-\tau}
\le C\sum_{j \in \mathbb{Z}^d} e^{-2cr_j^2}
\le C\int_{\R^d}e^{-c\|x-x_0\|^2}\,dx\le C.
\]

\medskip

\underline{Step 3} (Conclusion).
It remains to bound $\E[\sfW_2^2(\tilde{\mu}_n,\mu)]$.
Since $-\nabla^2\log p\succeq\ell I_d$, it follows from Talagrand's transport inequality for strongly log-concave distributions (cf. Corollary~2
of \cite{cordero2002some}) that
\[
\sfW_2^2(\tilde{\mu}_n,\mu)
\le\frac{2}{\ell}\sfKL(\tilde{\mu}_n\|\mu)
=\frac{2}{\ell}\sum_{j \in \mathbb{Z}^d}\frac{N_j}{n}\log\frac{N_j}{nw_j},
\]
where the equality follows from $d\tilde{\mu}_n/d\mu=N_j/(nw_j)$
on $Q_j$.

Since $N_j\sim\mathsf{Bin}(n,w_j)$, Jensen's inequality with respect to
the probability measure $\frac{N_j}{nw_j}\,d\Prob$ yields
\[
\begin{split}
\E\left[\frac{N_j}{n}\log\frac{N_j}{nw_j}\right]
&\le w_j\log\frac{\E[N_j^2]}{(nw_j)^2}\\
&=w_j\log\left(1+\frac{1-w_j}{nw_j}\right)\\
&\le Cn^{-\tau}w_j^{1-\tau},
\end{split}
\]
where the last inequality uses $\log(1+s)\le s^\tau/\tau$ for $s>0$.
Summing over $j$, we obtain
\[
\E[\sfW_2^2(\tilde{\mu}_n,\mu)]
\le Cn^{-\tau}\sum_{j \in \mathbb{Z}^d} w_j^{1-\tau}\le Cn^{-\tau}.
\]
Combining this bound with Step 2 and applying the triangle inequality
for $\sfW_2$ yields (\ref{eq: smoothed input rate}). This completes the proof.
\end{proof}

\section*{Acknowledgments}

\textbf{Statement of AI use.} The authors used ChatGPT 6.0, 6.2, and 6.3 Astra (``AI models'') to assist with technical proofs, generating figures, proofreading, and literature search. Back in 2025, the authors examined \cite{divol2025tight} and verified an $\varepsilon$-independent bound on $\|T_\varepsilon^{\mu,\hat{\nu}} - T_\varepsilon^{\mu,\nu}\|_{L^2(\mu)}$ for strongly log-concave marginals. The authors tried to extend this result under weaker assumptions and to varying both marginals, but without much success.  
With instructions on proof strategies and expected results from the authors,  the AI models constructed first rough proofs for Theorem~\ref{thm: stability} and other supporting results, and the authors independently and thoroughly revised, restructured, and verified the proofs and made explicit the connection with existing results.  The writing and exposition are due to the authors and reflect the authors' understanding of the problem, proof techniques, and related work. The authors take full responsibility for all aspects of the paper.

\bibliographystyle{alpha}
\bibliography{reference}
\end{document}